\documentclass[hidelinks,onefignum,onetabnum]{siamart251216}
\usepackage{amssymb,bm,mathrsfs,graphicx,booktabs,placeins,tikz}
\graphicspath{{figures/}}
\newcommand{\ALE}{D_t^{\mathrm{ALE}}}
\newcommand{\sci}[2]{#1\!\times\!10^{#2}}
\headers{Enthalpy Conservation for the Stefan Problem}{Z. Chen and S. Xiao}

\title{An enthalpy-conservative mixed finite element
	method for the Stefan problem on moving meshes
		}

\author{Zijie Chen\thanks{School of Mathematics and Statistics, Fuzhou University, Fuzhou 350108, Fujian, China (\email{zjchen1002@163.com}, \email{xiaosi@fzu.edu.cn}; corresponding author: Si Xiao).}
	\and Si Xiao\footnotemark[2]}

\begin{document}
\maketitle
\begin{abstract}
%	We present an enthalpy-conservative mixed finite element
%	method for the Stefan problem on fitted moving meshes.
%	Motivated by the Onsager variational principle, the mixed
%	formulation retains the inverse absolute temperature and
%	heat flux as independent variables.
%	Variational flux recovery is employed to ensure
%	consistency between the discrete heat balance and the
%	Stefan condition, while a conservative midpoint
%	discretization accounts for the simultaneous variation
%	of temperature and mesh geometry.
%	We establish exact semi-discrete and fully discrete
%	enthalpy balances in one and two dimensions and derive
%	a single-step defect identity that separates the
%	contributions of the interface flux and geometric
%	discretization to enthalpy imbalance.
%	Furthermore, we derive a fully discrete entropy identity
%	and establish conditional second-order bounds for the
%	spatial and temporal entropy defects.
%	Numerical experiments demonstrate nearly second-order
%	convergence in the temperature and heat flux $L^2$ errors
%	and the interface position error under joint space--time
%	refinement.
%	Comparisons among different discretizations illustrate
%	that flux recovery improves the interface flux and
%	velocity approximations, while the geometric correction
%	eliminates the remaining enthalpy imbalance.
%	%Further experiments confirm the applicability of the
%	%method to moving contact points and non-circular
%	%interfaces.
%	Further experiments demonstrate the applicability of the method to open interfaces with moving contact points and closed interfaces with non-circular shapes.
%	
	We present an enthalpy-conservative mixed finite element method for solving the Stefan problem on fitted moving meshes. 
	We first derive a mixed formulation of the Stefan problem using the Onsager variational principle, treating the inverse absolute temperature and heat flux as independent variables.
	In the spatial discretization, we recover the interface fluxes from the discrete heat equations and use them in the Stefan condition. For the time discretization, we replace the midpoint mass matrix by the mean of the mass matrices at the two time levels. We prove that the proposed method preserves the enthalpy balance at both the semi-discrete and fully discrete levels in one and two dimensions. We further derive an identity that identifies two sources of enthalpy imbalance, arising from the interface flux approximation and the time discretization on moving meshes. The mixed formulation also allows us to establish a fully discrete entropy identity and conditional second-order estimates for the spatial and temporal entropy defects. Numerical examples show that the method achieves nearly second-order convergence in the temperature and heat flux \(L^2\) errors and the interface position error under joint space–time refinement. 
The numerical results also show that variational flux recovery improves the accuracy of the interface flux and velocity, while the mass matrix correction eliminates the remaining enthalpy imbalance.
	Further experiments demonstrate the applicability of the method to open interfaces with moving contact points and non-circular closed interfaces.
\end{abstract}



\section{Introduction}\label{sec:introduction}

The Stefan problem describes the evolution of a phase boundary between solid and liquid phases and arises in crystal growth, metallurgy and thermal energy storage \cite{Stefan1891,Rubinstein1971,Crank1984,gupta2017classical}. In the classical two-phase problem, heat conduction in the two phases is coupled to the interface motion through the Stefan condition, which relates the normal velocity to the jump in heat flux. An important consequence of this coupling is the global enthalpy balance: the change in sensible heat and the latent heat associated with the change of phase volume must together equal the net heat supplied to the material. For a numerical method, maintaining this balance requires consistency between the discrete heat equations and the computed interface motion.

Numerical approaches to Stefan problems include enthalpy methods \cite{VollerCrossMarkatos1987,Elliott1987}, phase-field methods \cite{Caginalp1989,Karma1998}, level-set methods \cite{Chen1997,Papac2013} and unfitted finite element methods \cite{Carlier2023,Carlier2026}. Front-tracking and parametric finite element methods represent the interface explicitly \cite{Womble1989,Schmidt1996,Barrett2010}. Related mixed finite element formulations impose the interface law as a constraint \cite{DavisWalker2015,DavisWalker2017}. In the present work we use the arbitrary Lagrangian--Eulerian (ALE) framework \cite{HughesLiuZimmermann1981,donea_chapter} with a mesh fitted to each phase. Moving-mesh methods for Stefan problems have been developed in \cite{Mackenzie2000,Beckett2001,Baines2005,Baines2009}. In particular, Baines et al.\ \cite{Baines2005,Baines2009} determine the mesh motion using a distributed conservation principle. 
%A fitted mesh provides a direct representation of the phase volumes and the one-sided interface fluxes, but their discrete coupling need not preserve the enthalpy balance.
A fitted mesh allows us to track the interface explicitly and compute the volume of each phase directly. However, the resulting numerical scheme does not necessarily preserve the enthalpy balance. In this work, we aim to develop a moving mesh finite element method that preserves the enthalpy balance at both the semi-discrete and fully discrete levels. To achieve this goal, we need to address two difficulties.

The first difficulty lies in the evaluation of the interface flux. The global heat balance is obtained by testing the heat equations with the constant function. In a fitted Galerkin discretization, however, strong imposition of the melting temperature excludes the test functions associated with interface nodes, so the constant function is not admissible. As a result, the direct normal traces of the discrete heat fluxes need not be consistent with the heat balance implied by the Galerkin equations. One way to address this issue is to modify the test space to retain a partition of unity \cite{HubbardBainesJimack2009}. Here we use variational flux recovery \cite{BarrettElliott1986,hughes2000continuous,BrezziHughesSuli2001} to account for the omitted residual contributions. In particular, the recovered interface fluxes are used in the Stefan condition itself rather than merely as a postprocessing of the computed flux. This couples the heat balance and the interface motion at the semi-discrete level.

The second difficulty arises from time discretization on the moving mesh. Even when the semi-discrete enthalpy balance holds exactly, a standard midpoint discretization need not preserve it. Geometric conservation laws and conservative time discretizations for ALE methods have been studied extensively \cite{Farhat2001,FormaggiaNobile2004,BoffiGastaldi2004}, including in a finite volume setting for the Stefan problem \cite{GusevMazhorova2024}. On two-dimensional triangular meshes with linear nodal trajectories, integrating the midpoint normal velocity over the interface and the time step gives the exact increment of phase volume, whereas the midpoint mass matrix does not in general give the correct weight for the temperature increment in the discrete transport identity. 
Replacing it by the mean of the endpoint mass matrices yields a conservative ALE update.
%Replacing it by the mean of the endpoint mass matrices eliminates this geometric defect. 
The essential point for the Stefan problem is to use this same conservative heat residual in the recovery of the fluxes that drive the interface, thereby making the sensible and latent heat increments consistent.

%In addition to enthalpy conservation, we are interested in the entropy structure of the discrete Stefan problem. To this end, our mixed formulation is motivated by the Onsager variational principle \cite{Onsager1931,Onsager1931II,doi2011onsager,Doi2013,Doi2015}, which provides a framework for irreversible processes and has been used in the modeling and numerical approximation of moving-interface problems \cite{qian2006variational,BrenerTemkin2012,XuDiDoi2016,Xu2023,Xiao2025,ChenLiuXu2025}. Applied to the Stefan problem, the principle identifies the inverse absolute temperature as the multiplier of local energy conservation. Retaining this variable together with the heat flux in the finite element formulation provides the basis for our analysis of the discrete entropy balance.

In addition to enthalpy conservation, we are also interested in the entropy structure of the Stefan problem. The Onsager variational principle  \cite{Onsager1931,Onsager1931II,doi2011onsager,Doi2013,Doi2015} provides a natural framework for modeling irreversible processes and has recently been used to develop structure-preserving numerical methods for moving-interface problems \cite{qian2006variational,BrenerTemkin2012,XuDiDoi2016,Xu2023,Xiao2025,ChenLiuXu2025}. In this work, we use the Onsager principle to derive a mixed formulation of the Stefan problem, in which the inverse absolute temperature and heat flux are treated as independent variables. This formulation allows us to study both the enthalpy balance and the entropy structure at the discrete level.

%The main contributions of this work are as follows.
%\begin{enumerate}
%	\item We construct a mixed moving-mesh finite element method in which the interface and exterior fluxes are recovered from the Galerkin residual. We establish the exact semi-discrete enthalpy balance and identify the imbalance introduced by using direct interface flux traces.
%	\item We develop a conservative midpoint discretization for fitted simplicial meshes in one and two dimensions. A discrete transport identity and an exact phase-volume identity yield the fully discrete enthalpy balance. We further derive a single-step defect identity that separates the effects of the interface flux and the changing mesh geometry, explaining why both flux recovery and the geometric correction are needed in general.
%	\item We derive a fully discrete entropy identity consisting of the nonnegative dissipation term, the source contribution and two explicit defects due to spatial projection and time discretization. Under uniform positivity and boundedness assumptions, we establish $O(h^2)$ and $O(\tau^2)$ bounds for the respective defects.
%\end{enumerate}
The main contributions of this work are as follows.
\begin{enumerate}
\item  We develop a mixed moving mesh finite element method for the Stefan problem. By recovering the interface and exterior heat fluxes from the discrete heat equations, we establish an exact semi-discrete enthalpy balance. We also identify the enthalpy imbalance caused by using the direct interface fluxes.
\item We construct a conservative midpoint scheme for the Stefan problem in one and two dimensions and prove its fully discrete enthalpy balance. Moreover, we derive a defect identity that explains the distinct roles of flux recovery and mass matrix correction in enthalpy conservation.
\item  We establish a fully discrete entropy identity for the proposed scheme. The identity contains two defects arising from spatial projection and time discretization. Under suitable positivity and boundedness assumptions, we prove that these defects are of order \(O(h^2)\) and \(O(\tau^2)\), respectively.
\end{enumerate}

%Numerical experiments demonstrate the accuracy of the proposed method and illustrate the distinct roles of flux recovery and geometric correction. The annular benchmarks show that flux recovery improves the interface flux and velocity errors, while the combined construction eliminates both sources of enthalpy imbalance.% The entropy defects decrease under refinement, and further tests illustrate the applicability of the method to moving contact points and non-circular interfaces.
%The entropy defects decrease under refinement, and further tests illustrate the applicability of the method to open interfaces with moving contact points and non-circular closed interfaces.

Numerical examples demonstrate the accuracy of the proposed method and support the theoretical results. In particular, we show that variational flux recovery improves the accuracy of the interface flux and velocity, while the mass matrix correction eliminates the remaining enthalpy imbalance. The spatial and temporal entropy defects decrease under refinement. Further examples demonstrate the applicability of the method to open interfaces with moving contact points and non-circular closed interfaces.

The remainder of the paper is organized as follows. Section~\ref{sec:model} presents the thermodynamic model and mixed formulation. Section~\ref{sec:scheme} develops the conservative moving-mesh finite element method and analyzes its discrete enthalpy and entropy balances. Numerical experiments are presented in Section~\ref{sec:numerical}, and concluding remarks are given in Section~\ref{sec:conclusions}. The proof of the entropy defect bounds and additional numerical results are provided in Appendices~\ref{app:bound} and~\ref{app:conv}, respectively.

\section{Thermodynamic formulation of the Stefan problem}\label{sec:model}

\subsection{Model and thermodynamic variables}
\begin{figure}[!htbp]
	\centering
	\begin{tikzpicture}[x=1cm,y=1cm,>=latex]
		\def\front{(4.1,3.4) .. controls (2.9,2.1) and (6.1,1.3) .. (4.9,0)}
		\fill[blue!6] (0,0) -- (0,3.4) -- \front -- cycle;
		\fill[black!4] (9,3.4) -- \front -- (9,0) -- cycle;
		\draw[semithick] (0,0) rectangle (9,3.4);
		\draw[very thick] \front coordinate[pos=.5] (M) coordinate[pos=.22] (G);
		\node[align=center] at (1.85,1.7) {Liquid\\[3pt]$\Omega_1(t)$};
		\node[align=center] at (7.15,1.7) {Solid\\[3pt]$\Omega_2(t)$};
		\draw[->,thick] (M) -- ++(1.05,1) node[right] {$\bm n$};
		\draw[<-] (G) -- ++(-.9,.39) node[left] {$\Gamma(t)$};
		\draw[<-] (0,1.7) -- ++(-.55,0) node[left] {$\Gamma_{D,1}(t)$};
		\draw[<-] (9,1.7) -- ++(.55,0) node[right] {$\Gamma_{D,2}(t)$};
		\fill (4.1,3.4) circle (1.55pt) (4.9,0) circle (1.55pt);
	\end{tikzpicture}
	\caption{A two-phase domain with an open interface. The dots mark the contact points, which can move along the fixed exterior boundary.}
	\label{fig:two_phase_domain}
\end{figure}
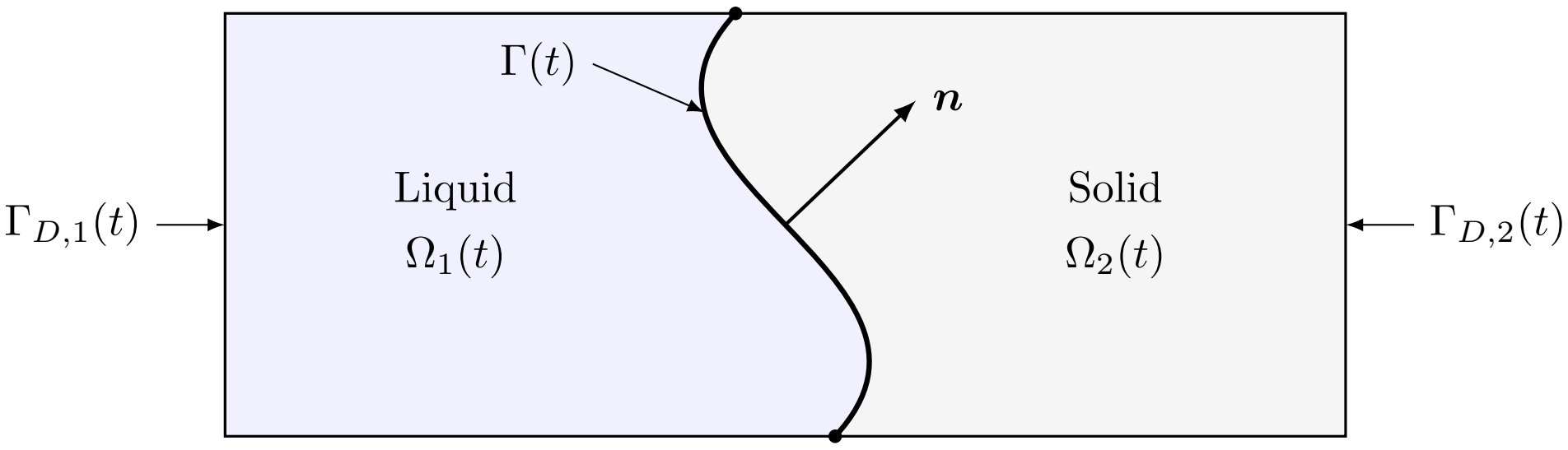

Let $\Omega\subset\mathbb R^d$, $d=1,2$, be a fixed bounded domain consisting of the liquid phase $\Omega_1(t)$ and the solid phase $\Omega_2(t)$, separated by an interface $\Gamma(t)$ (Figure~\ref{fig:two_phase_domain}). Let $\bm n$ point from the liquid to the solid, so that a positive normal velocity $V_n$ increases the liquid volume. We denote the exterior boundary of each phase by $\Gamma_{D,k}(t)=\partial\Omega_k(t)\cap\partial\Omega$ and the outward unit normal to $\Omega_k(t)$ by $\bm n_k$. On $\Gamma(t)$, $\bm n_1=\bm n$ and $\bm n_2=-\bm n$.

We consider heat conduction without convection, volume change upon phase transition, mechanical work or surface energy. The phases have a common constant volumetric heat capacity $C$, constant conductivities $\kappa_k>0$, and latent heat per unit volume $\mathcal L>0$. The absolute temperatures $T_k$ are assumed to be positive in their respective phases and satisfy $T_1=T_2=T_m>0$ on $\Gamma$ and $T_k=T_{D,k}>0$ on $\Gamma_{D,k}$, with compatible initial and boundary data. At a contact point, $T_{D,k}=T_m$. Hereafter, we suppress the time argument when no confusion can arise.

Taking the solid at $T_m$ as reference, the energy densities are
\[
e_1(T)=C(T-T_m)+\mathcal L,\qquad e_2(T)=C(T-T_m).
\]
The thermodynamic relations $de_k=T\,ds_k$ and $e_1(T_m)-T_ms_1(T_m)=e_2(T_m)-T_ms_2(T_m)$ give the entropy densities
\[
s_1(T)=C\log(T/T_m)+\mathcal L/T_m,\qquad
s_2(T)=C\log(T/T_m).
\]
The heat fluxes $\bm q_k$ satisfy local energy conservation and the Stefan condition,
\begin{align}
	\partial_t e_k+\nabla\cdot\bm q_k&=0 &&\text{in }\Omega_k,\label{eq:bulk}\\
	\mathcal L V_n&=\sum_{k=1}^2\bm q_k\cdot\bm n_k
	&&\text{on }\Gamma.\label{eq:jump}
\end{align}

\subsection{The Onsager variational principle}\label{sec:onsager}
The material entropy is
\[
S=\sum_k\int_{\Omega_k}s_k(T_k)\,d\bm x
=C\sum_k\int_{\Omega_k}\log(T_k/T_m)\,d\bm x
+\frac{\mathcal L}{T_m}|\Omega_1|.
\]
By Reynolds' transport theorem,
\[
\dot S=\sum_k\int_{\Omega_k}\frac{\partial_t e_k}{T_k}\,d\bm x
+\frac{\mathcal L}{T_m}\int_\Gamma V_n\,ds.
\]
The exterior thermal reservoirs receive entropy at rate
\[
\dot S_{\rm res}=\sum_k\int_{\Gamma_{D,k}}
\frac{\bm q_k\cdot\bm n_k}{T_{D,k}}\,ds.
\]
Associated with the thermodynamic force $\nabla(1/T_k)$, we introduce the quadratic dissipation function
\[
\Phi_S=\frac12\sum_k\int_{\Omega_k}
\frac{|\bm q_k|^2}{\kappa_k T_k^2}\,d\bm x.
\]
For a given temperature field and interface configuration, the Onsager variational principle \cite{qian2006variational,doi2011onsager} determines the rates $(\partial_t e_k,\bm q_k,V_n)$ by minimizing the Rayleighian
\[
\mathcal R_S=\Phi_S-\dot S-\dot S_{\rm res}
\]
subject to \eqref{eq:bulk} and \eqref{eq:jump}. Introducing Lagrange multipliers $\lambda_k$ in $\Omega_k$ and $\mu$ on $\Gamma$, we obtain
\begin{align*}
	\mathscr L={}&\mathcal R_S+
	\sum_k\int_{\Omega_k}\lambda_k(\partial_t e_k+\nabla\cdot\bm q_k)\,d\bm x\ +\int_\Gamma\mu\left(\mathcal L V_n-\sum_k\bm q_k\cdot\bm n_k\right)\,ds.
\end{align*}
Stationarity with respect to $\partial_t e_k$ and $\bm q_k$ in the interior yields
\begin{equation}
	\lambda_k=\frac{\partial s_k}{\partial e_k}=\frac1{T_k},
	\qquad \frac{\bm q_k}{\kappa_k T_k^2}=\nabla\lambda_k.
	\label{eq:thermodynamic_variable}
\end{equation}
The boundary terms from the flux variations give $\lambda_k=T_{D,k}^{-1}$ on $\Gamma_{D,k}$ and $\lambda_1=\lambda_2=\mu$ on $\Gamma$. Variation with respect to $V_n$ gives $\mu=T_m^{-1}$, consistent with the prescribed melting temperature. Variations of the multipliers recover the energy constraints. Eliminating $\lambda_k$ from \eqref{eq:thermodynamic_variable} recovers Fourier's law, $\bm q_k=-\kappa_k\nabla T_k$.

\subsection{Mixed formulation and thermodynamic balances}\label{sec:mixed}
Introduce the relative temperature, scaled flux, thermal diffusivity and scaled latent heat
\[
u_k=T_k-T_m,\qquad \bm J_k=\bm q_k/C,\qquad
\alpha_k=\kappa_k/C,\qquad L=\mathcal L/C,
\]
and set $g_k=T_{D,k}-T_m$. Retaining the inverse absolute temperature and heat flux as independent variables gives the mixed system
\begin{equation}
	\left\{
	\begin{aligned}
		\lambda_k&=(T_m+u_k)^{-1}, &&\text{in }\Omega_k,\quad k=1,2,\\
		\bm J_k&=\alpha_k(T_m+u_k)^2\nabla\lambda_k, &&\text{in }\Omega_k,\\
		\partial_tu_k+\nabla\cdot\bm J_k&=f_k, &&\text{in }\Omega_k,\\
		u_k&=g_k, &&\text{on }\Gamma_{D,k},\\
		u_1=u_2&=0, &&\text{on }\Gamma,\\
		LV_n&=\sum_k\bm J_k\cdot\bm n_k, &&\text{on }\Gamma.
	\end{aligned}
	\right.
	\label{eq:model}
\end{equation}
Here $f_k=0$ in the source-free model derived above; prescribed sources are included for manufactured solutions. The traces of $\lambda_k$ are $(T_m+g_k)^{-1}$ on $\Gamma_{D,k}$ and $T_m^{-1}$ on $\Gamma$. The one-phase reduction follows by setting $u_2=0$, $\bm J_2=\bm 0$, $f_2=0$ and $\lambda_2=T_m^{-1}$, with only the active phase contributing to the heat flux.

The scaled total enthalpy and material entropy are
\begin{align*}
	\mathcal H&=\sum_k\int_{\Omega_k}u_k\,d\bm x+L|\Omega_1|,  \quad
	\mathcal S=\sum_k\int_{\Omega_k}\log(T_k/T_m)\,d\bm x
	+\frac{L}{T_m}|\Omega_1|.
\end{align*}
The corresponding reservoir entropy rate and dissipation function are
\[
\dot{\mathcal S}_{\rm res}=\sum_k\int_{\Gamma_{D,k}}
\frac{\bm J_k\cdot\bm n_k}{T_{D,k}}\,ds,\qquad
\Phi=\frac12\sum_k\int_{\Omega_k}\frac{|\bm J_k|^2}{\alpha_kT_k^2}\,d\bm x.
\]
Since $u_k$ and $\log(T_k/T_m)$ vanish on $\Gamma$, Reynolds' transport theorem gives
\begin{align*}
	\frac{d\mathcal H}{dt}
	&=\sum_k\int_{\Omega_k}\partial_tu_k\,d\bm x+L\int_\Gamma V_n\,ds,\quad
	\frac{d\mathcal S}{dt}
	=\sum_k\int_{\Omega_k}\frac{\partial_tu_k}{T_k}\,d\bm x
	+\frac{L}{T_m}\int_\Gamma V_n\,ds.
\end{align*}
Testing the bulk heat equations with $1$ and $\lambda_k=1/T_k$, respectively, and using the Stefan condition to cancel the interface terms, we obtain
\begin{align}
	\frac{d\mathcal H}{dt}+\sum_k\int_{\Gamma_{D,k}}
	\bm J_k\cdot\bm n_k\,ds&=\sum_k\int_{\Omega_k} f_k\,d\bm x,
	\label{eq:contH}\\
	\frac{d\mathcal S}{dt}+\dot{\mathcal S}_{\rm res}&=2\Phi+
	\sum_k\int_{\Omega_k}\frac{f_k}{T_k}\,d\bm x.
	\label{eq:contS}
\end{align}
In particular, for $f_k=0$, the combined entropy of the material and reservoirs is nondecreasing. The mixed discretization below retains the constitutive relations in \eqref{eq:thermodynamic_variable}, rather than discretizing the Rayleighian itself. The balances \eqref{eq:contH} and \eqref{eq:contS} will serve as the starting point for its analysis.

\section{A conservative mixed moving-mesh finite element method}\label{sec:scheme}
We discretize the mixed system \eqref{eq:model} on a fitted moving mesh. The spatial discretization first recovers the fluxes that enter the Stefan condition from the discrete heat balance. A conservative midpoint update then accounts for the simultaneous variation of temperature and mesh geometry. We analyze both enthalpy and entropy balances before describing the numerical implementation.

\subsection{Finite element spaces and ALE formulation}\label{sec:spaces}

For $k=1,2$, let $\mathcal T_{h,k}(t)$ be a simplicial mesh of $\Omega_{h,k}(t)$ with nodes $\bm P_{k,a}(t)$. The meshes match on $\Gamma_h(t)$. In one dimension $\Gamma_h$ is a point. In two dimensions it is a closed polygon or a polygonal arc with endpoints on the exterior boundary. These endpoints, called contact nodes, may slide along the fixed exterior boundary. We denote the exterior part of $\partial\Omega_{h,k}$ by $\Gamma_{D,h,k}$. The normal $\bm n_h$ on $\Gamma_h$ points from phase~1 to phase~2, and $\bm n_{k,h}$ is outward with respect to $\Omega_{h,k}$. The outer boundary of the computational domain is fixed and polygonal (or consists of fixed endpoints in one dimension). Throughout this section, we assume that the meshes remain conforming, nondegenerate and orientation preserving, with fixed mesh connectivity.

On each phase we use the continuous piecewise linear finite element space
\[
S_{h,k}(t)=\big\{v_h\in C^0(\overline{\Omega_{h,k}(t)})\;:\;
v_h|_K\in\mathbb P_1(K)\ \text{for every } K\in\mathcal T_{h,k}(t)\big\}.
\]
Let $S_{h,k}^0(t)$ consist of the functions in $S_{h,k}(t)$ with zero trace on $\partial\Omega_{h,k}(t)$, and let $S_{\Gamma,h}(t)$ denote the common trace space on $\Gamma_h(t)$. The nodal basis moves with the mesh and satisfies $\phi_{k,a}(\bm P_{k,b}(t),t)=\delta_{ab}$. We represent the relative temperature and the mesh velocity by
\begin{align*}
	u_{h,k}(\bm x,t)&=\sum_a U_{k,a}(t)\,\phi_{k,a}(\bm x,t),\quad \bm w_{h,k}(\bm x,t)=\sum_a\dot{\bm P}_{k,a}(t)\,\phi_{k,a}(\bm x,t).
\end{align*}
The two phases share the positions and velocities of their interface nodes. At these nodes, including the contact nodes, $U_{k,a}(t)=0$. At all other exterior boundary nodes $U_{k,a}(t)=g_k(\bm P_{k,a}(t),t)$. We also assume that the discrete absolute temperatures satisfy $T_{h,k}=T_m+u_{h,k}\ge T_*>0$.

On each moving element the basis functions are constant along mesh trajectories, so
\[
\ALE\phi_{k,a}=\partial_t\phi_{k,a}+\bm w_{h,k}\cdot\nabla\phi_{k,a}=0.
\]
Consequently, the rate following the mesh and the rate at a fixed spatial point are related by
\begin{equation}
	\ALE u_{h,k}=\sum_a\dot U_{k,a}(t)\,\phi_{k,a}(\bm x,t),\qquad
	\theta_{h,k}:=\partial_t u_{h,k}
	=\ALE u_{h,k}-\bm w_{h,k}\cdot\nabla u_{h,k}.
	\label{eq:ale}
\end{equation}
At an interface node, $\dot U_{k,a}=0$ even when $\dot{\bm P}_{k,a}\ne\bm 0$. At an exterior node off the interface, the chain rule gives
\begin{equation}
	\dot U_{k,a}=\partial_tg_k(\bm P_{k,a}(t),t)
	+\dot{\bm P}_{k,a}(t)\cdot\nabla g_k(\bm P_{k,a}(t),t).
	\label{eq:chain}
\end{equation}
Thus only the interior temperature coefficients have independent rates. We suppress the time argument when the current configuration is clear.

We write $(\cdot,\cdot)_k$ and $(\cdot,\cdot)_{\Sigma}$ for the $L^2$ inner products on $\Omega_{h,k}$ and on a boundary portion $\Sigma$. In one dimension the pairing at a boundary point is ordinary multiplication. 
We use two nodal extensions. The function $\mathcal E_{\Gamma,k}\xi_h$
copies the interface trace to all interface nodes, including contact
nodes, and vanishes at every other node. The function
$\mathcal E_{D,k}\psi_h$ copies the exterior trace only to exterior
nodes off the interface and is zero elsewhere. With this choice the
two extensions and the interior basis count every node exactly once.

\paragraph{Mesh motion}\label{sec:mesh}
In two dimensions, the vector interface velocity $\bm w_{\Gamma,h}\in[S_{\Gamma,h}]^2$ is reconstructed from the normal velocity $V_{n,h}$ and a prescribed tangential velocity $V_{\tau,h}$ (zero unless stated otherwise). Let $S_{\Gamma,h}^{C,0}\subset S_{\Gamma,h}$ consist of functions vanishing at the contact nodes and let $\bm\tau_h$ denote the edgewise unit tangent. We impose
\begin{subequations}\label{eq:reconstruct}
	\begin{align}
		(\bm w_{\Gamma,h}\cdot\bm n_h,\xi_h)_{\Gamma_h}&=(V_{n,h},\xi_h)_{\Gamma_h}, &&\forall\xi_h\in S_{\Gamma,h},\label{eq:normal}\\
		(\bm w_{\Gamma,h}\cdot\bm\tau_h,\xi_h)_{\Gamma_h}&=(V_{\tau,h},\xi_h)_{\Gamma_h}, &&\forall\xi_h\in S_{\Gamma,h}^{C,0},\\
		\bm w_{\Gamma,h}(\bm P_c)\cdot\bm\nu_{D,c}&=0, &&\text{at each contact node }\bm P_c,
	\end{align}
\end{subequations}
where $\bm\nu_{D,c}$ is the normal to the exterior wall containing $\bm P_c$. We assume that this square linear system is nonsingular. In one dimension, $w_{\Gamma,h}n_h=V_{n,h}$. For an interface given by a graph $x=s(y,t)$ one may instead keep $y$ fixed and solve \eqref{eq:normal} for the horizontal velocity. If $\bm n_h\cdot\bm e_x>0$ on each edge, the weighted mass matrix is positive definite. We use this reconstruction in Section~\ref{subsec:ex5}.

The interior mesh velocities are obtained by discrete harmonic extension,
\begin{equation}
	(\nabla\bm w_{h,k},\nabla\bm\zeta_h)_k=0,
	\qquad\forall\bm\zeta_h\in[S_{h,k}^0]^d,
	\label{eq:harmonic}
\end{equation}
with $\bm w_{\Gamma,h}$ on $\Gamma_h$ and a prescribed tangential velocity on $\Gamma_{D,h,k}$ that keeps exterior corners fixed. At exterior nodes away from the contacts we either fix the node ($\bm w_{h,k}=\bm 0$) or interpolate linearly along each exterior side between the contact velocity and the adjacent fixed corner. In one dimension \eqref{eq:harmonic} reduces to linear interpolation between the endpoint velocities. In all cases, $\bm w_{h,k}\cdot\bm n_{k,h}=0$ on $\Gamma_{D,h,k}$, and for fixed tangential and exterior data the mesh velocity depends affinely on $V_{n,h}$.

\subsection{Variational flux recovery and semi-discrete scheme}\label{sec:recovery}
For the discretization of \eqref{eq:model}, define the bulk heat residual
\[
r_{h,k}=\theta_{h,k}+\nabla\cdot\bm J_{h,k}-f_k.
\]
The Galerkin heat equation imposes $(r_{h,k},\eta_h)_k=0$ for all $\eta_h\in S_{h,k}^0$. Since the melting temperature is imposed strongly, the equations associated with interface nodes are omitted. In particular, the constant function is not an admissible test, and the direct normal trace of $\bm J_{h,k}$ need not give the flux consistent with the discrete heat balance.

Following variational flux recovery \cite{BarrettElliott1986,hughes2000continuous,BrezziHughesSuli2001}, we use the residual moments at the constrained nodes to define the outward flux functionals
\begin{align}
	\langle q_{\Gamma,k}^*,\xi_h\rangle
	&= (\bm J_{h,k}\cdot\bm n_{k,h},\xi_h)_{\Gamma_h}
	-(r_{h,k},\mathcal E_{\Gamma,k}\xi_h)_k,\label{eq:intflux}\\
	\langle q_{D,k}^*,\psi_h\rangle
	&= (\bm J_{h,k}\cdot\bm n_{k,h},\psi_h)_{\Gamma_{D,h,k}}
	-(r_{h,k},\mathcal E_{D,k}\psi_h)_k.\label{eq:extflux}
\end{align}
The direct boundary integrals use the full traces, including the contact nodes; only the residual terms are assigned by the nodal extensions. For a closed interface, integration by parts gives
\[
\langle q_{\Gamma,k}^*,\xi_h\rangle
= (\bm J_{h,k},\nabla\mathcal E_{\Gamma,k}\xi_h)_k
-(\theta_{h,k}-f_k,\mathcal E_{\Gamma,k}\xi_h)_k.
\]
Thus the recovered flux includes the heat storage and source contributions from the interface nodal patches.

At each boundary node we prescribe $\lambda_{h,k}=1/T_{h,k}$. Thus $\lambda_{h,k}=T_m^{-1}$ on $\Gamma_h$, and its exterior trace $\lambda_{D,h,k}$ interpolates $(T_m+g_k)^{-1}$ at the exterior nodes off the interface. The two phases have independent flux degrees of freedom on $\Gamma_h$, allowing a jump in the normal heat flux. At a given temperature and mesh configuration, the semi-discrete scheme seeks $\lambda_{h,k}\in S_{h,k}$, $\bm J_{h,k}\in[S_{h,k}]^d$, $V_{n,h}\in S_{\Gamma,h}$ and the interior temperature rates such that
\begin{subequations}\label{eq:scheme}
	\begin{align}
		(\lambda_{h,k}-T_{h,k}^{-1},\eta_h)_k&=0,
		&&\forall\eta_h\in S_{h,k}^0,\label{eq:proj}\\
		\left(\frac{\bm J_{h,k}}{\alpha_kT_{h,k}^2},\bm\zeta_h\right)_k
		&=(\nabla\lambda_{h,k},\bm\zeta_h)_k,
		&&\forall\bm\zeta_h\in[S_{h,k}]^d,\label{eq:flux}\\
		(r_{h,k},\eta_h)_k&=0,
		&&\forall\eta_h\in S_{h,k}^0,\label{eq:heat}\\
		L(V_{n,h},\xi_h)_{\Gamma_h}
		&=\sum_k\langle q_{\Gamma,k}^*,\xi_h\rangle,
		&&\forall\xi_h\in S_{\Gamma,h},\label{eq:stefan}
	\end{align}
\end{subequations}
The first three equations hold for $k=1,2$. These equations, together with the mesh motion in Section~\ref{sec:spaces}, form a system for the temperature rates and mesh velocities at a given state. Since $r_{h,k}$ contains $\theta_{h,k}$, the Stefan condition is coupled to the heat equations, rather than evaluated by postprocessing a bulk flux. In the one-phase reduction only the active phase contributes to the bulk and flux sums throughout this section, and the latent heat term is retained.

Under exact integration, the effect of the recovery can be seen directly from the constant test. Although $1\notin S_{h,k}^0$, its interior and constrained nodal parts give, by \eqref{eq:heat} and \eqref{eq:intflux}--\eqref{eq:extflux},
\[
(\theta_{h,k}-f_k,1)_k+\langle q_{\Gamma,k}^*,1\rangle+
\langle q_{D,k}^*,1\rangle=0.
\]
Define $\mathcal H_h=\sum_k(u_{h,k},1)_k+L|\Omega_{h,1}|$. Since $u_{h,k}=0$ on $\Gamma_h$ and the exterior boundary has zero normal velocity, the transport theorem and \eqref{eq:normal} (or its one-dimensional counterpart) imply
\[
\dot{\mathcal H}_h
=\sum_k(\theta_{h,k},1)_k+L(V_{n,h},1)_{\Gamma_h}.
\]
Using \eqref{eq:stefan} therefore gives the exact semi-discrete enthalpy balance
\begin{equation}
	\dot{\mathcal H}_h+\sum_k\langle q_{D,k}^*,1\rangle
	=\sum_k(f_k,1)_k.
	\label{eq:htransport}
\end{equation}
If the interface is instead advanced using the direct normal traces, the residual of \eqref{eq:htransport} equals $\sum_k(r_{h,k},\mathcal E_{\Gamma,k}1)_k$ evaluated on that solution. This explains the need for the recovery at the moving interface.

\subsection{A conservative midpoint discretization}\label{sec:time}

The semi-discrete balance does not automatically imply a balance of the finite enthalpy increment. On a simplex $K$ the integral of a linear temperature equals $|K|$
times its mean nodal value $\bar u_K$. The finite change of this product
satisfies
\[
\delta_\tau(|K|\bar u_K)
=\tfrac12(|K^+|+|K^-|)\,\delta_\tau\bar u_K
+\tfrac12(\bar u_K^++\bar u_K^-)\,\delta_\tau|K|,
\]
where $-$ and $+$ denote the two endpoints of a step and $\delta_\tau$
denotes the forward difference divided by the step length. The first
coefficient is the mean of the endpoint volumes. Lemma~\ref{lem:transport} extends
this product rule to transported finite element tests.

\subsubsection{Discrete transport and phase volume}
Given the nodal positions $\bm P_{k,a}^n$ and temperature coefficients $U_{k,a}^n$ at $t^n$, let $\tau=t^{n+1}-t^n$ and $t^m=t^n+\tau/2$. Throughout this section we write $-,m,+$ for the time levels $n,n+\tfrac12,n+1$ and $\delta_\tau z=(z^+-z^-)/\tau$. Using a common nodal numbering over the step, we move the nodes linearly with the midpoint velocities $\bm w_{k,a}^m$:
\[
\bm P_{k,a}^+=\bm P_{k,a}^-+\tau\bm w_{k,a}^m,\qquad
\bm P_{k,a}^m=\frac12(\bm P_{k,a}^-+\bm P_{k,a}^+),
\]
and set $\bm P_{k,a}(s)=\bm P_{k,a}^m+s\bm w_{k,a}^m$ for $s=t-t^m\in[-\tau/2,\tau/2]$. The resulting meshes, domains, interface and finite element spaces at time level $r\in\{-,m,+\}$ carry the superscript $r$, with $L^2$ inner products $(\cdot,\cdot)_k^r$ and $(\cdot,\cdot)_{\Gamma_h^r}$. The mesh assumptions in Section~\ref{sec:spaces} are required to hold along the entire linear nodal paths. The endpoint temperatures satisfy $T_{h,k}^\pm\ge T_*>0$, which also ensures $T_{h,k}^m\ge T_*$.

On each midpoint simplex $K\in\mathcal T_{h,k}^m$, the affine map $\bm X_K(\bm x,s)=\bm x+s\bm w_{h,k}^m(\bm x)$ has Jacobian determinant
\begin{equation}
	J_K(s)=\det\bigl(I+s\nabla\bm w_{h,k}^m|_K\bigr)
	=1+s\,b_K+s^2 D_K,
	\label{eq:jacobian_poly}
\end{equation}
where $b_K=\nabla\cdot\bm w_{h,k}^m|_K$, and $D_K=\det(\nabla\bm w_{h,k}^m|_K)$ for $d=2$ while $D_K=0$ for $d=1$. Define the midpoint temperature and discrete ALE rate by
\[
U_{k,a}^m=\frac{U_{k,a}^-+U_{k,a}^+}{2},\qquad
\dot U_{k,a}^m=\delta_\tau U_{k,a}.
\]
Set $\bm w_{h,k}^m=\sum_a\bm w_{k,a}^m\phi_{k,a}^m$ and
$T_{h,k}^m=T_m+u_{h,k}^m$, where $u_{h,k}^m$ has nodal values $U_{k,a}^m$.
The two rates at the midpoint are
\[
\dot u_{A,h,k}^m=\sum_a\dot U_{k,a}^m\phi_{k,a}^m,\qquad
\theta_{h,k}^m=\dot u_{A,h,k}^m-\bm w_{h,k}^m\cdot\nabla u_{h,k}^m .
\]
At interface nodes $U_{k,a}^+=0$. At other boundary nodes impose
$U_{k,a}^+=g_k(\bm P_{k,a}^+,t^+)$. In particular the midpoint value
at a moving boundary node averages the data at its two endpoint positions.
For $\eta_k=\sum_a\eta_{k,a}\phi_{k,a}^m$, write
$\eta_k^\pm=\sum_a\eta_{k,a}\phi_{k,a}^\pm$ for the transported tests.

\begin{lemma}[Discrete transport identity]\label{lem:transport}
	Let $M_k^r$ be the mass matrix of $S_{h,k}^r$ ($r\in\{-,m,+\}$), and let $M_K^m$ denote the element mass matrix on $K$. We define $M_{D,k}^m$ as the weighted mass matrix assembled from $D_K M_K^m$. Then
	\begin{equation}
		\widetilde M_k^m:=\frac{M_k^++M_k^-}{2}
		=M_k^m+\frac{\tau^2}{4}M_{D,k}^m,
		\qquad \delta_\tau M_k = M_{b,k}^m,
		\label{eq:corrected_mass}
	\end{equation}
	where $M_{b,k}^m$ is assembled from $b_K M_K^m$. Moreover, if $u_{h,k}^m=0$ on $\Gamma_h^m$ and $\bm w_{h,k}^m\cdot\bm n_{k,h}^m=0$ on $\Gamma_{D,h,k}^m$, then for every $\eta_k\in S_{h,k}^m$,
	\begin{equation}
		\frac{(u_{h,k}^+,\eta_k^+)_k^+-(u_{h,k}^-,\eta_k^-)_k^-}{\tau}
		+(u_{h,k}^m\bm w_{h,k}^m,\nabla\eta_k)_k^m
		=(\theta_{h,k}^m,\eta_k)_k^m+C_k^m(\eta_k),
		\label{eq:discrete_transport}
	\end{equation}
	where the geometric correction functional is
	\begin{equation}
		C_k^m(\eta_k):=\frac{\tau^2}{4}\sum_{K\in\mathcal T_{h,k}^m}
		D_K(\dot u_{A,h,k}^m,\eta_k)_K.
		\label{eq:geom_corr}
	\end{equation}
\end{lemma}
\begin{proof}
	Because the nodal basis is transported by $\bm X_K(\cdot,s)$, changing variables to $K\in\mathcal T_{h,k}^m$ at $s=\pm\tau/2$ yields
	$M_K^\pm=(1\pm\tfrac{\tau}{2}b_K+\tfrac{\tau^2}{4}D_K)M_K^m$.
	Averaging and differencing these two identities and summing over $K$ gives \eqref{eq:corrected_mass}. By the discrete product rule $\delta_\tau(M_k\bm U_k)=\widetilde M_k^m\delta_\tau\bm U_k+(\delta_\tau M_k)\bm U_k^m$, the first term on the left of \eqref{eq:discrete_transport} equals
	$(\dot u_{A,h,k}^m,\eta_k)_k^m+C_k^m(\eta_k)+(u_{h,k}^m\nabla\cdot\bm w_{h,k}^m,\eta_k)_k^m$.
	Integrating $(u_{h,k}^m\bm w_{h,k}^m,\nabla\eta_k)_k^m$ by parts over $\Omega_{h,k}^m$, the boundary integral vanishes because $u_{h,k}^m\bm w_{h,k}^m\cdot\bm n_{k,h}^m=0$ on $\partial\Omega_{h,k}^m$, leaving $-(\bm w_{h,k}^m\cdot\nabla u_{h,k}^m,\eta_k)_k^m-(u_{h,k}^m\nabla\cdot\bm w_{h,k}^m,\eta_k)_k^m$. Adding the two expressions cancels the divergence term and gives \eqref{eq:discrete_transport}.
\end{proof}

By \eqref{eq:corrected_mass}, $\widetilde M_k^m=\tfrac12(M_k^++M_k^-)$ is symmetric positive definite whenever both endpoint meshes are nondegenerate, even if $D_K$ changes sign across elements. Moreover, $C_k^m\equiv 0$ in one dimension, on stationary meshes, and for two-dimensional meshes moving purely along one coordinate direction (as for the open front).

\begin{lemma}[Exact change of phase volume]\label{lem:volume}
	For $d\in\{1,2\}$, under the assumptions above and the midpoint normal velocity relation $(\bm w_{\Gamma,h}^m\cdot\bm n_h^m,\xi_h)_{\Gamma_h^m}=(V_{n,h}^m,\xi_h)_{\Gamma_h^m}$,
	\begin{equation}
		\delta_\tau|\Omega_{h,1}|
		=(\bm w_{\Gamma,h}^m\cdot\bm n_h^m,1)_{\Gamma_h^m}
		=(V_{n,h}^m,1)_{\Gamma_h^m}.
		\label{eq:exact_volume}
	\end{equation}
\end{lemma}
\begin{proof}
	For each $K\in\mathcal T_{h,1}^m$, \eqref{eq:jacobian_poly} gives $|K^\pm|=|K|(1\pm\tfrac{\tau}{2}b_K+\tfrac{\tau^2}{4}D_K)$. Subtracting cancels the even powers of $\tau$, leaving $\delta_\tau|K|=|K|b_K=\int_K\nabla\cdot\bm w_{h,1}^m\,d\bm x$. Summing over $K\in\mathcal T_{h,1}^m$ and applying the divergence theorem gives $\delta_\tau|\Omega_{h,1}|=(\bm w_{\Gamma,h}^m\cdot\bm n_h^m,1)_{\Gamma_h^m}$, since $\bm w_{h,1}^m\cdot\bm n_{1,h}^m=0$ on $\Gamma_{D,h,1}^m$. Taking $\xi_h=1$ in the midpoint normal velocity relation yields \eqref{eq:exact_volume}.
\end{proof}

\subsubsection{Fully discrete mixed scheme}
We now use the same recovery as in \eqref{eq:intflux}--\eqref{eq:extflux}, but with the heat residual consistent with the discrete transport identity. Define the conservative fully discrete bulk heat residual $\mathcal R_{h,k}^m\in(S_{h,k}^m)'$ by
\begin{equation}
	\langle\mathcal R_{h,k}^m,\eta_k\rangle
	:=(\theta_{h,k}^m+\nabla\cdot\bm J_{h,k}^m-f_k^m,\eta_k)_k^m+C_k^m(\eta_k),
	\label{eq:full_residual}
\end{equation}
where $f_k^m(\bm x)=f_k(\bm x,t^m)$. By Lemma~\ref{lem:transport}, \eqref{eq:full_residual} is algebraically identical to the conservative ALE form
\[
\langle\mathcal R_{h,k}^m,\eta_k\rangle
=\frac{(u_{h,k}^+,\eta_k^+)_k^+-(u_{h,k}^-,\eta_k^-)_k^-}{\tau}
+(u_{h,k}^m\bm w_{h,k}^m,\nabla\eta_k)_k^m
+(\nabla\cdot\bm J_{h,k}^m-f_k^m,\eta_k)_k^m.
\]
Using the nodal extensions $\mathcal E_{\Gamma,k}^m$ and $\mathcal E_{D,k}^m$ on $\mathcal T_{h,k}^m$ (with contact-node residuals assigned to $\mathcal E_{\Gamma,k}^m$), we define the fully discrete recovered outward fluxes
\begin{align}
	\langle q_{\Gamma,k}^{*,m},\xi_h\rangle
	&=(\bm J_{h,k}^m\cdot\bm n_{k,h}^m,\xi_h)_{\Gamma_h^m}
	-\langle\mathcal R_{h,k}^m,\mathcal E_{\Gamma,k}^m\xi_h\rangle,
	\label{eq:full_intflux}\\
	\langle q_{D,k}^{*,m},\psi_h\rangle
	&=(\bm J_{h,k}^m\cdot\bm n_{k,h}^m,\psi_h)_{\Gamma_{D,h,k}^m}
	-\langle\mathcal R_{h,k}^m,\mathcal E_{D,k}^m\psi_h\rangle.
	\label{eq:full_extflux}
\end{align}
Prescribing $\lambda_{h,k}^m=T_m^{-1}$ on $\Gamma_h^m$ and $\lambda_{h,k}^m(\bm P_{k,a}^m)=(T_m+U_{k,a}^m)^{-1}$ at exterior nodes off $\Gamma_h^m$, the conservative midpoint scheme seeks $(U_{k,a}^+,\lambda_{h,k}^m,\bm J_{h,k}^m,V_{n,h}^m,\bm w_{h,k}^m)$ such that
\begin{subequations}\label{eq:full_scheme}
	\begin{align}
		\bigl(\lambda_{h,k}^m-(T_{h,k}^m)^{-1},\eta_h\bigr)_k^m&=0,
		&&\forall\eta_h\in S_{h,k}^{0,m},\label{eq:full_proj}\\
		\left(\frac{\bm J_{h,k}^m}{\alpha_k(T_{h,k}^m)^2},\bm\zeta_h\right)_k^m
		&=(\nabla\lambda_{h,k}^m,\bm\zeta_h)_k^m,
		&&\forall\bm\zeta_h\in[S_{h,k}^m]^d,\label{eq:full_flux}\\
		\langle\mathcal R_{h,k}^m,\eta_h\rangle&=0,
		&&\forall\eta_h\in S_{h,k}^{0,m},\label{eq:full_heat}\\
		L(V_{n,h}^m,\xi_h)_{\Gamma_h^m}
		&=\sum_k\langle q_{\Gamma,k}^{*,m},\xi_h\rangle,
		&&\forall\xi_h\in S_{\Gamma,h}^m,\label{eq:full_stefan}
	\end{align}
\end{subequations}
together with \eqref{eq:reconstruct} and \eqref{eq:harmonic} on the
midpoint mesh, using the alternatives in Section~\ref{sec:spaces} for the
one-dimensional and graph cases. The first three equations hold in each
phase. We denote the exterior trace of $\lambda_{h,k}^m$ by $\lambda_{D,h,k}^m$. Relative to the standard midpoint discretization of the semi-discrete system, the correction is precisely the replacement of $M_k^m$ by $\widetilde M_k^m$ in the heat residual, including its use in both flux recoveries. The residual terms involve $\dot u_{A,h,k}^m$, so the interior temperatures and interface positions must be determined together.

\subsection{Discrete thermodynamic balances}\label{sec:balance}

\subsubsection{Enthalpy balance and sources of conservation error}
The identities below assume exact integration unless indicated otherwise. The fully discrete counterpart of the weak phase balance follows directly from the nodal decomposition of test functions.

\begin{lemma}[Fully discrete weak balance]\label{lem:weak}
	For any $\eta_k\in S_{h,k}^m$ with interface trace $\xi$ and exterior trace $\psi_k$, the solution of \eqref{eq:full_scheme} satisfies
	\begin{equation}
		\begin{aligned}
			&\frac{(u_{h,k}^+,\eta_k^+)_k^+-(u_{h,k}^-,\eta_k^-)_k^-}{\tau}
			+(u_{h,k}^m\bm w_{h,k}^m-\bm J_{h,k}^m,\nabla\eta_k)_k^m\\
			&\qquad+\langle q_{\Gamma,k}^{*,m},\xi\rangle
			+\langle q_{D,k}^{*,m},\psi_k\rangle
			=(f_k^m,\eta_k)_k^m,
		\end{aligned}
		\label{eq:phase}
	\end{equation}
	and equivalently
	\begin{equation}
		\begin{aligned}
			&(\theta_{h,k}^m-f_k^m,\eta_k)_k^m+C_k^m(\eta_k)
			-(\bm J_{h,k}^m,\nabla\eta_k)_k^m\\
			&\qquad+\langle q_{\Gamma,k}^{*,m},\xi\rangle
			+\langle q_{D,k}^{*,m},\psi_k\rangle=0.
		\end{aligned}
		\label{eq:weak}
	\end{equation}
\end{lemma}
\begin{proof}
	Decompose $\eta_k=\eta_k^0+\mathcal E_{\Gamma,k}^m\xi+\mathcal E_{D,k}^m\psi_k$ with $\eta_k^0\in S_{h,k}^{0,m}$. By \eqref{eq:full_heat}, $\langle\mathcal R_{h,k}^m,\eta_k\rangle=\langle\mathcal R_{h,k}^m,\mathcal E_{\Gamma,k}^m\xi\rangle+\langle\mathcal R_{h,k}^m,\mathcal E_{D,k}^m\psi_k\rangle$. Integrating $(\nabla\cdot\bm J_{h,k}^m,\eta_k)_k^m$ by parts and substituting \eqref{eq:full_intflux}--\eqref{eq:full_extflux} gives \eqref{eq:phase} and \eqref{eq:weak} via Lemma~\ref{lem:transport}.
\end{proof}

Let $\mathcal H_h^r=\sum_k(u_{h,k}^r,1)_k^r+L|\Omega_{h,1}^r|$ for $r\in\{-,+\}$ denote the endpoint enthalpies.

\begin{theorem}[Fully discrete enthalpy balance]\label{thm:H}
	For an exact solution of the algebraic equations \eqref{eq:full_scheme}, the enthalpy satisfies
	\begin{equation}
		\delta_\tau\mathcal H_h+\sum_k\langle q_{D,k}^{*,m},1\rangle
		=\sum_k(f_k^m,1)_k^m.
		\label{eq:balance}
	\end{equation}
\end{theorem}
\begin{proof}
	Taking $\eta_k=1$ in \eqref{eq:phase} and summing over the phases gives the increment of sensible heat. Adding $L$ times \eqref{eq:exact_volume} yields
	\[
	\delta_\tau\mathcal H_h+\sum_k\langle q_{D,k}^{*,m},1\rangle
	-\sum_k(f_k^m,1)_k^m
	=L(V_{n,h}^m,1)_{\Gamma_h^m}
	-\sum_k\langle q_{\Gamma,k}^{*,m},1\rangle.
	\]
	The right-hand side vanishes by \eqref{eq:full_stefan}.
\end{proof}

%To identify the contributions of flux recovery and geometric correction to the enthalpy balance, 
To identify the contributions of flux recovery and mass matrix correction to the enthalpy balance,
we consider the following
two choices independently: the midpoint mass matrix $M_k^m$
or the corrected mass matrix $\widetilde M_k^m$, and the
direct or recovered interface flux in the Stefan condition.
In all cases, the exterior flux is recovered using the same
residual as in the bulk heat equation.
The four combinations are denoted by Schemes A--D:
\begin{center}
	\begin{tabular}{@{}lll@{}}
		\toprule
		Mass matrix & Direct flux & Recovered flux\\
		\midrule
		$M_k^m$            & A & B\\
		$\widetilde M_k^m$ & C & D\\
		\bottomrule
	\end{tabular}
\end{center}

Define the single-step enthalpy residual by
\[
R_H^m=\delta_\tau\mathcal H_h
+\sum_k\left[
\langle q_{D,k}^{*,m},1\rangle-(f_k^m,1)_k^m
\right],
\]
where $q_{D,k}^{*,m}$ is the recovered exterior flux of
the corresponding scheme.

The geometric and interface flux defects are denoted by
\[
G^m=\sum_k C_k^m(1),
\qquad
I^m=\sum_k\langle\mathcal R_{h,k}^m,
\mathcal E_{\Gamma,k}^m1\rangle.
\]
For the ordinary midpoint discretization, $I^m$ is evaluated
with the geometric correction $C_k^m$ omitted from the
heat residual. Thus each defect is evaluated on the solution
of the corresponding scheme.

\begin{corollary}[Sources of enthalpy imbalance]
	\label{cor:imbalance}
	The single-step enthalpy residual satisfies
	\begin{equation}
		R_H^m=
		\begin{cases}
			G^m+I^m, & \text{Scheme A},\\
			G^m,     & \text{Scheme B},\\
			I^m,     & \text{Scheme C},\\
			0,       & \text{Scheme D},
		\end{cases}
		\label{eq:lost}
	\end{equation}
\end{corollary}

\begin{proof}
%	If the geometric correction is omitted, 
	If the mass matrix correction is omitted,the weak balance
	\eqref{eq:phase} acquires the additional term
	$C_k^m(\eta_k)$ on its right-hand side.
	Taking $\eta_k=1$ and summing over the phases gives
	the contribution $G^m$.
	
	If the direct normal fluxes are used in the Stefan condition,
	the difference between the direct and recovered interface
	fluxes contributes $I^m$ to the enthalpy residual.
	Combining these two contributions with
	\eqref{eq:exact_volume} gives \eqref{eq:lost}.
\end{proof}

The proposed Scheme D eliminates both defects.
In Scheme A, the two defects may partially cancel.
The enthalpy balance remains exact under numerical quadrature,
provided that the polynomial terms are integrated exactly and
the same source quadrature is used in the scheme and the
balance identity.

\subsubsection{Entropy identity and defect estimates}\label{sec:analysis}
We next establish the discrete counterpart of \eqref{eq:contS} for \eqref{eq:full_scheme}. We assume exact integration, including the terms that contain $T^{-1}$, $T^{-2}$ and $\log(T/T_m)$; the effect of quadrature on the identity and the bounds is not analyzed. Unlike the enthalpy balance, the entropy identity uses the discrete inverse temperature as a test function, together with the constitutive equation for the flux.

Define the discrete bulk and material entropies at $r\in\{-,+\}$ by
\[
\mathcal S_{b,h}^r=\sum_k\int_{\Omega_{h,k}^r}\log\frac{T_{h,k}^r}{T_m}\,d\bm x,
\qquad
\mathcal S_h^r=\mathcal S_{b,h}^r+\frac{L}{T_m}|\Omega_{h,1}^r|,
\]
and the midpoint reservoir entropy rate and dissipation by
\[
\dot{\mathcal S}_{{\rm res},h}^{*,m}=\sum_k\langle q_{D,k}^{*,m},\lambda_{D,h,k}^m\rangle,
\qquad
2\Phi_h^m=\sum_k\left(\frac{\bm J_{h,k}^m}{\alpha_k(T_{h,k}^m)^2},\bm J_{h,k}^m\right)_k^m.
\]

\begin{theorem}[Fully discrete entropy identity]\label{thm:S}
	The solution of \eqref{eq:full_scheme} satisfies
	\begin{equation}
		\delta_\tau\mathcal S_h+\dot{\mathcal S}_{{\rm res},h}^{*,m}
		=2\Phi_h^m+\sum_k\bigl(f_k^m,(T_{h,k}^m)^{-1}\bigr)_k^m
		+\mathcal D_x^m+\mathcal D_t^m,
		\label{eq:full_entropy}
	\end{equation}
	where the spatial projection defect and temporal discretization defect are
	\begin{subequations}\label{eq:full_defect}
		\begin{align}
			\mathcal D_x^m&=\sum_k\bigl((T_{h,k}^m)^{-1}-\lambda_{h,k}^m,\theta_{h,k}^m-f_k^m\bigr)_k^m,\\
			\mathcal D_t^m&=\delta_\tau\mathcal S_{b,h}
			-\sum_k\bigl(\theta_{h,k}^m,(T_{h,k}^m)^{-1}\bigr)_k^m
			-\sum_k C_k^m(\lambda_{h,k}^m).
		\end{align}
	\end{subequations}
\end{theorem}
\begin{proof}
	Take $\eta_k=\lambda_{h,k}^m$ in \eqref{eq:weak}, sum over $k=1,2$, and use \eqref{eq:full_flux} with $\bm\zeta_h=\bm J_{h,k}^m$ together with \eqref{eq:full_stefan} for $\xi_h=T_m^{-1}$. This yields
	\[
	\sum_k(\theta_{h,k}^m-f_k^m,\lambda_{h,k}^m)_k^m+\sum_k C_k^m(\lambda_{h,k}^m)
	+\frac{L}{T_m}(V_{n,h}^m,1)_{\Gamma_h^m}+\dot{\mathcal S}_{{\rm res},h}^{*,m}=2\Phi_h^m.
	\]
	By \eqref{eq:exact_volume}, the third term is the difference
	quotient of the latent entropy. Subtract the first two terms from
	$\delta_\tau\mathcal S_{b,h}-\sum_k(f_k^m,(T_{h,k}^m)^{-1})_k^m$
	and add and subtract $\sum_k(\theta_{h,k}^m,(T_{h,k}^m)^{-1})_k^m$.
	The resulting difference is exactly $\mathcal D_x^m+\mathcal D_t^m$
	in \eqref{eq:full_defect}, proving \eqref{eq:full_entropy}.
\end{proof}

The defects have no prescribed sign; the identity does not guarantee discrete entropy increase.

\begin{proposition}[Conditional bound for the entropy defects]\label{prop:bound}
	Let $h$ denote the largest element diameter on the two midpoint meshes. Assume $T_{h,k}^\pm\ge T_*>0$ and that, for $0<\tau\le\tau_0$,
	\begin{equation}
		\begin{aligned}
			\|\nabla T_{h,k}^m\|_\infty+\|\theta_{h,k}^m-f_k^m\|_2&\le A,\\
			\|\dot u_{A,h,k}^m\|_\infty+\|\nabla\bm w_{h,k}^m\|_\infty&\le A
			\qquad(k=1,2),
		\end{aligned}
		\label{eq:entropy_hyp}
	\end{equation}
	where the norms are taken over $\Omega_{h,k}^m$ and $T_*,A$ are
	independent of $h,\tau$ and the step index. There is a constant $C$ depending
	only on $A,T_*,\tau_0,d$ and the domain volume such that
	\begin{equation}
		|\mathcal D_x^m|\le Ch^2,\qquad |\mathcal D_t^m|\le C\tau^2.
		\label{eq:bound}
	\end{equation}
	
\end{proposition}
The proof is given in Appendix~\ref{app:bound}.

\subsection{Numerical implementation}\label{sec:nonlinear}

At a given state, the semi-discrete rates can be obtained by the following sequence:
\begin{enumerate}
	\item Solve \eqref{eq:proj} for the inverse temperature in each phase.
	\item Solve \eqref{eq:flux} for the heat flux. Both steps solve symmetric positive definite mass-matrix systems.
	\item Solve \eqref{eq:heat}, \eqref{eq:stefan}, \eqref{eq:reconstruct} and \eqref{eq:harmonic} for the interior temperature rates and the mesh and interface velocities in a coupled linear system (with the stated reconstruction alternatives). The boundary rates follow from \eqref{eq:chain}.
\end{enumerate}
Assuming the coupled linear system is nonsingular, we use these rates as a predictor for the midpoint scheme, for which the mesh and temperature depend on the unknown endpoint. The coupled midpoint equations are solved by an iteration with an approximate Jacobian.

We use the interior rates $\bm d_{k,I}=\delta_\tau\bm U_{k,I}$ and the mesh
velocities as primary variables. At each iterate we form the endpoint coordinates and interior
temperatures from $\bm P^+=\bm P^-+\tau\bm w$ and
$\bm U_I^+=\bm U_I^-+\tau\bm d_I$. We evaluate the boundary data at these
endpoint positions before averaging the nodal values. We solve the midpoint
projection and flux equations to obtain the current $\lambda$ and $\bm J$.

For the linear correction we hold the midpoint basis, normals, mass matrices
and flux weight $1/(\alpha_k T^2)$ fixed at their current values. With
$T=T_{h,k}^m$ and $u=u_{h,k}^m$, we use the variations
\[
\Delta(T^{-1})=-\Delta u/T^2,\qquad
\Delta\theta=\Delta\dot u_A-\Delta\bm w\cdot\nabla u
-\bm w\cdot\nabla\Delta u .
\]
Here $\bm d_k=\delta_\tau\bm U_k$ includes the prescribed boundary
rates. The variation $\Delta u$ has midpoint coefficients $\tau\Delta\bm d_I/2$ at
interior nodes and zero at interface nodes. At a moving exterior node
its coefficient is $\tfrac{\tau}{2}\nabla g_k(\bm P_a^+,t^+)\cdot\Delta\bm w_a$.
We use these variations in the projection, heat and recovered flux equations
and solve for the corrections to the rates, velocities, inverse temperature
and flux together.

In particular, with the geometry frozen, the variation of the
mass term is $\widetilde M_k^m\Delta\bm d_k$, including the induced
boundary rates. At each new iterate we reassemble the equations on the trial mesh,
including the corrected mass matrix and the boundary data. After the projection and flux solves, the iteration stops when the maximum absolute entry of the remaining residual blocks---comprising the interior heat equations, the Stefan condition and the applicable mesh equations---falls below a prescribed tolerance. The balance diagnostics are evaluated from the accepted states.

\section{Numerical experiments}\label{sec:numerical}
In this section, we present numerical experiments to examine the accuracy and thermodynamic properties of the proposed scheme (Scheme D). We first test its convergence using one- and two-dimensional Stefan problems. We then compare the four schemes introduced in Section~\ref{sec:balance}.1 to study the effects of variational flux recovery and the mass matrix correction on interface motion and enthalpy conservation. We also examine the spatial and temporal entropy defects and consider examples with moving contact points and a non-circular interface.

In all tests, we take $L=1$ and use $M$ uniform time steps. We use four-point Gauss quadrature on intervals and a four-point quadrature rule exact for quadratic polynomials on triangles. When an exact solution is available, we use it to prescribe the initial and exterior data. At contact nodes the melting temperature takes precedence. Unless otherwise stated, we take $T_m=1$ and set the nonlinear residual tolerance to $10^{-12}$. For Scheme D in the equal-diffusivity annulus and for all high-contrast runs, we use a tolerance of $10^{-13}$. For the entropy diagnostics of Scheme D in the equal-diffusivity annulus, we use a $5\times5$ Gauss rule mapped to the triangle by the Duffy transformation.

At the final time $t^M$, we measure the temperature error in the broken $L^2$ norm and $H^1$ seminorm and the heat flux error in the broken $L^2$ norm. Let $e_{u,k}=u_{h,k}^M-u_k(\cdot,t^M)$ and $\bm e_{J,k}=\bm J_{h,k}^M-\bm J_k(\cdot,t^M)$. We define
\[
E_{u,L^2}^2=\sum_k\|e_{u,k}\|_k^2,\quad
E_{u,H^1}^2=\sum_k\|\nabla e_{u,k}\|_k^2,\quad
E_{J,L^2}^2=\sum_k\|\bm e_{J,k}\|_k^2 .
\]
Here $\|\cdot\|_k$ is taken over $\Omega_{h,k}^M$. For Schemes A--D, we compute the final heat flux by solving \eqref{eq:full_proj}--\eqref{eq:full_flux} on the final mesh with the final temperature. We also compute the maximum front position error $E_{\Gamma,\infty}$ over all time levels. For circular fronts, we measure the radial error over the entire polygon, including the edge interiors. For the open front, we use the maximum horizontal position error.

To examine the enthalpy balance, we define
\[
B_H^n=\mathcal H_h^n-\mathcal H_h^0+
\tau\sum_{j=0}^{n-1}(Q^{j+1/2}-F^{j+1/2}),\qquad
B_{\max}=\max_{0\le n\le M}|B_H^n|,
\]
where $Q^m=\sum_k\langle q_{D,k}^{*,m},1\rangle$ and
$F^m=\sum_k(f_k^m,1)_k^m$ denote the total recovered exterior heat flux and the source contribution for the scheme being tested. The net heat exchange is accumulated independently of the endpoint enthalpy.

\subsection{Accuracy and convergence}\label{subsec:accuracy}
\subsubsection{Joint space--time refinement}
\paragraph{One-dimensional two-phase similarity solution}
We first consider the two-phase Stefan problem on $(0,1)$ with $\alpha_1=0.5$ and $\alpha_2=1$. The interface position is given by $s(t)=\gamma\sqrt{t+t_s}$. Let $z_k=x/(2\sqrt{\alpha_k(t+t_s)})$ and $a_k=\gamma/(2\sqrt{\alpha_k})$. The exact solution \cite{Crank1984} is
\[
u_1=1-\frac{\operatorname{erf}(z_1)}{\operatorname{erf}(a_1)}
\quad(x<s(t)),\qquad
u_2=-1+\frac{\operatorname{erfc}(z_2)}{\operatorname{erfc}(a_2)}
\quad(x>s(t)).
\]
The Stefan condition gives $\gamma\simeq0.47961139$. We take $t_s=(0.4/\gamma)^2$ so that $s(0)=0.4$. The boundary value $u_2(1,t)$ is time-dependent. In the numerical test, we use $N/2$ uniform elements in each phase and set $M=N$. The time interval is $0\le t\le1$.

\paragraph{Two-dimensional two-phase annulus}
We next consider the two-phase Stefan problem on an annulus $0.2<r=|\bm x|<1$. The interface is an expanding circle with radius $R(t)=2\xi\sqrt t$, where $\xi=0.2$. Phase~1 lies between the inner wall and the moving circle. The exact solution is given by
\[
u_k=A_k\left[E_1\!\left(\frac{r^2}{4\alpha_kt}\right)
-E_1\!\left(\frac{\xi^2}{\alpha_k}\right)\right],
\qquad E_1(z)=\int_z^\infty e^{-p}\frac{dp}{p}.
\]
We take $A_1=0.1$ and determine $A_2$ from the Stefan condition,
\[
A_2=\frac{\alpha_1 A_1 e^{-\xi^2/\alpha_1}-L\xi^2}{\alpha_2}
e^{\xi^2/\alpha_2}.
\]
In this test, we take $\alpha_1=\alpha_2=1$. Each phase has $N$ radial layers and $4N$ angular subdivisions. We set $M=20N$ and the time interval is $1\le t\le2.25$.

Table~\ref{tab:joint_conv} shows the numerical errors under joint space--time refinement for both problems. We see that the convergence rates are close to second order for the temperature and heat flux in the $L^2$ norm and for the front position, and to first order for the temperature in the broken $H^1$ seminorm. Meanwhile, the cumulative enthalpy imbalance $B_{\max}$ remains below $2.5\times10^{-13}$ on all tested grids. These results show that the proposed scheme preserves the enthalpy balance while maintaining good accuracy.

\begin{table}[htbp!]
	\centering
	\caption{Accuracy of Scheme D under joint space--time refinement. Parentheses give observed orders computed using the actual ratios of $N$. The front error for the annulus includes polygon edge interiors.}
	\label{tab:joint_conv}
	\footnotesize
	\setlength{\tabcolsep}{2pt}
	\renewcommand{\arraystretch}{1.13}
	\begin{tabular*}{\linewidth}{@{\extracolsep{\fill}}rccccc@{}}
		\toprule
		$N$ & $E_{u,L^2}$ & $E_{u,H^1}$ & $E_{J,L^2}$ & $E_{\Gamma,\infty}$ & $B_{\max}$ \\
		\midrule
		\multicolumn{6}{@{}l}{\emph{One-dimensional two-phase similarity solution, $M=N$}} \\
		20 & $4.91\!\times\!10^{-4}$ \phantom{(0.00)} & $2.61\!\times\!10^{-2}$ \phantom{(0.00)} & $2.69\!\times\!10^{-3}$ \phantom{(0.00)} & $1.62\!\times\!10^{-5}$ \phantom{(0.00)} & $2.02\!\times\!10^{-14}$ \\
		40 & $1.32\!\times\!10^{-4}$ \textnormal{(1.89)} & $1.45\!\times\!10^{-2}$ \textnormal{(0.85)} & $7.06\!\times\!10^{-4}$ \textnormal{(1.93)} & $4.16\!\times\!10^{-6}$ \textnormal{(1.96)} & $3.30\!\times\!10^{-14}$ \\
		80 & $3.42\!\times\!10^{-5}$ \textnormal{(1.95)} & $7.59\!\times\!10^{-3}$ \textnormal{(0.94)} & $1.82\!\times\!10^{-4}$ \textnormal{(1.95)} & $1.21\!\times\!10^{-6}$ \textnormal{(1.78)} & $4.19\!\times\!10^{-14}$ \\
		160 & $8.67\!\times\!10^{-6}$ \textnormal{(1.98)} & $3.87\!\times\!10^{-3}$ \textnormal{(0.97)} & $4.71\!\times\!10^{-5}$ \textnormal{(1.95)} & $3.42\!\times\!10^{-7}$ \textnormal{(1.82)} & $6.00\!\times\!10^{-15}$ \\
		\midrule
		\multicolumn{6}{@{}l}{\emph{Two-dimensional two-phase annulus, $M=20N$}} \\
		2 & $1.06\!\times\!10^{-2}$ \phantom{(0.00)} & $1.64\!\times\!10^{-1}$ \phantom{(0.00)} & $3.70\!\times\!10^{-2}$ \phantom{(0.00)} & $3.56\!\times\!10^{-2}$ \phantom{(0.00)} & $2.42\!\times\!10^{-13}$ \\
		4 & $2.90\!\times\!10^{-3}$ \textnormal{(1.87)} & $8.59\!\times\!10^{-2}$ \textnormal{(0.93)} & $1.09\!\times\!10^{-2}$ \textnormal{(1.76)} & $9.04\!\times\!10^{-3}$ \textnormal{(1.98)} & $9.06\!\times\!10^{-14}$ \\
		6 & $1.33\!\times\!10^{-3}$ \textnormal{(1.91)} & $5.86\!\times\!10^{-2}$ \textnormal{(0.94)} & $5.23\!\times\!10^{-3}$ \textnormal{(1.82)} & $4.05\!\times\!10^{-3}$ \textnormal{(1.98)} & $1.54\!\times\!10^{-13}$ \\
		8 & $7.65\!\times\!10^{-4}$ \textnormal{(1.94)} & $4.45\!\times\!10^{-2}$ \textnormal{(0.96)} & $3.05\!\times\!10^{-3}$ \textnormal{(1.87)} & $2.28\!\times\!10^{-3}$ \textnormal{(1.99)} & $4.50\!\times\!10^{-14}$ \\
		\bottomrule
	\end{tabular*}
\end{table}

\begin{figure}[htbp!]
	\centering
	\includegraphics[width=.94\linewidth]{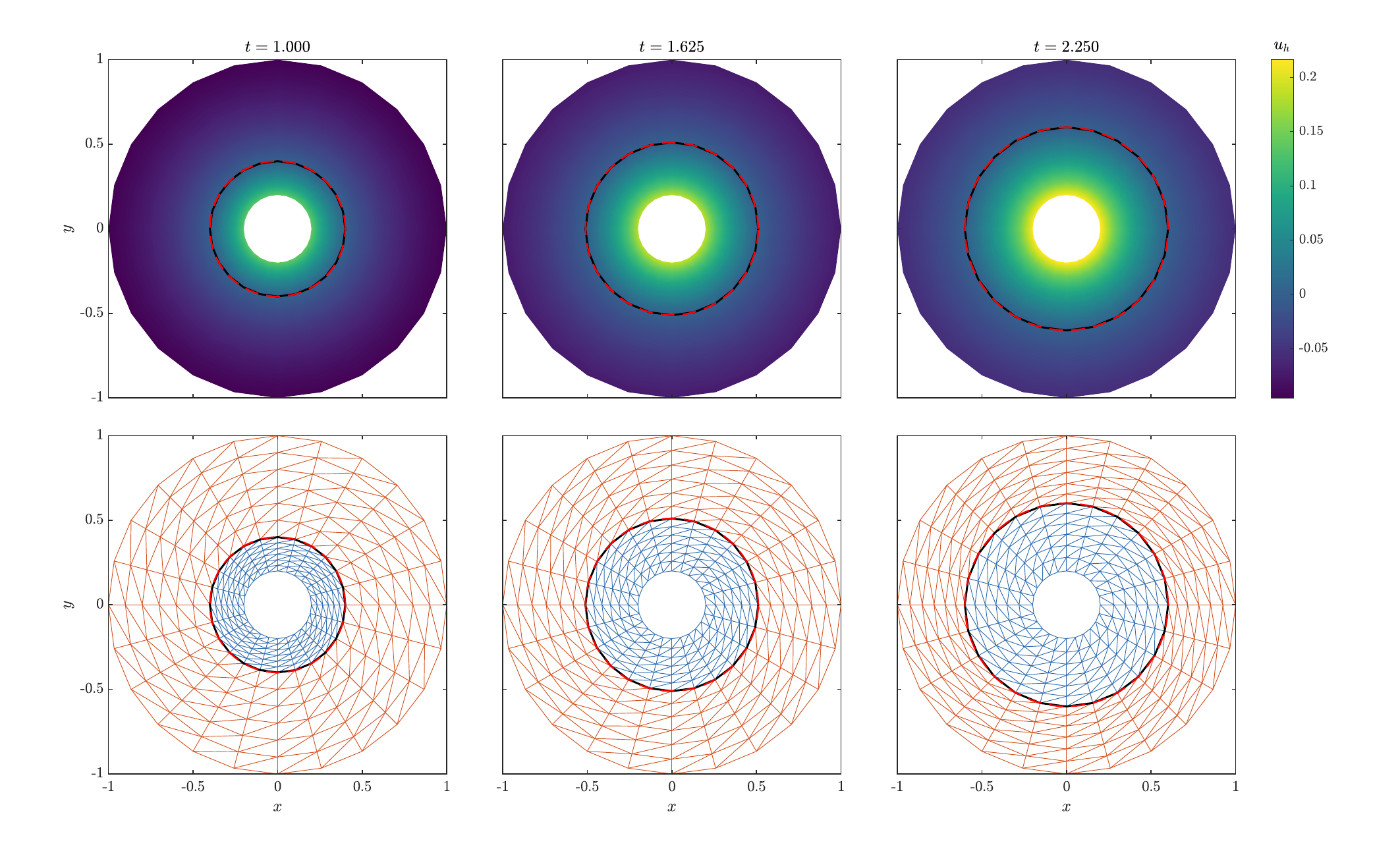}
	\caption{Two-phase annulus computed with Scheme D ($N=6$, $M=120$). Temperatures and fitted meshes at $t=1,1.625,2.25$. The black polygon and the dashed red circle show the computed and exact fronts.}
	\label{fig:annulus_2d}
\end{figure}

Figure~\ref{fig:annulus_2d} shows the temperature distribution and the fitted meshes for the annular problem at different times. We see that the numerical fronts agree well with the exact ones.

Further results for the one-dimensional single-phase problem with a receding front and the two-dimensional Frank problem, as well as the temperature profiles for the one-dimensional two-phase problem, are given in Appendix~\ref{app:conv}.

\subsubsection{Time refinement at fixed spatial resolution}
To examine the temporal accuracy of the scheme, we fix the initial mesh of the annular problem at $N=6$ and compare the numerical solutions obtained with time steps $\tau$ and $\tau/2$. The final meshes have the same connectivity but different vertex positions. We transfer the solution computed with time step $\tau$ to the finer-in-time mesh using the piecewise affine map between corresponding vertices. Let $\Delta\bm U_k$ denote the difference of the final temperature coefficient vectors. We define
\[
d_u^2(\tau)=\sum_k\Delta\bm U_k^\top M_{k,\tau/2}\Delta\bm U_k,\qquad
d_\Gamma(\tau)=\max_{a\in\mathcal N_\Gamma}
|\bm P_{a,\tau}-\bm P_{a,\tau/2}|,
\]
where $M_{k,\tau/2}$ is the final mass matrix for the run with time step $\tau/2$ and $\mathcal N_\Gamma$ is the set of interface node indices.

Table~\ref{tab:temporal_conv} shows the differences between the solutions on successive time grids. For the finer time grids, both the temperature and interface differences decrease by approximately a factor of four when the time step is halved. This shows a second-order convergence behavior, consistent with the midpoint discretization of the coupled temperature and mesh evolution.

\begin{table}[htbp!]
	\centering
	\caption{Time refinement in the annulus at $N=6$. Each row compares two runs with time steps $\tau$ and $\tau/2$ at $t=2.25$. Orders are $\log_2(d(2\tau)/d(\tau))$.}
	\label{tab:temporal_conv}
	\footnotesize
	\setlength{\tabcolsep}{2pt}
	\renewcommand{\arraystretch}{1.13}
	\begin{tabular*}{\linewidth}{@{\extracolsep{\fill}}rcccc@{}}
		\toprule
		$\tau$ & $d_u(\tau)$ & Order & $d_\Gamma(\tau)$ & Order \\
		\midrule
		$1/24$ & $2.73\!\times\!10^{-6}$ & -- & $4.70\!\times\!10^{-6}$ & -- \\
		$1/48$ & $1.66\!\times\!10^{-7}$ & 4.04 & $1.14\!\times\!10^{-6}$ & 2.05 \\
		$1/96$ & $4.14\!\times\!10^{-8}$ & 2.00 & $2.85\!\times\!10^{-7}$ & 2.00 \\
		$1/192$ & $1.04\!\times\!10^{-8}$ & 2.00 & $7.11\!\times\!10^{-8}$ & 2.00 \\
		\bottomrule
	\end{tabular*}
\end{table}

\subsection{Effects of variational flux recovery and mass matrix correction}\label{subsec:ablation}

To study the effects of variational flux recovery and the mass matrix correction, we compare Schemes A--D in Corollary~\ref{cor:imbalance} for the equal-diffusivity annular problem in Section~\ref{subsec:accuracy}.

We first examine the accuracy of the fluxes used to move the interface. Let $\mathcal Q_{k,h}^m$ denote the one-sided interface flux functional used in the Stefan condition of each scheme. We define $q_{k,h}^m\in S_{\Gamma,h}^m$ by
\[
(q_{k,h}^m,\xi_h)_{\Gamma_h^m}
=\langle\mathcal Q_{k,h}^m,\xi_h\rangle,
\qquad \forall\xi_h\in S_{\Gamma,h}^m.
\]
We measure the interface flux and normal velocity errors by
\[
E_q^2=\frac1M\sum_m\sum_k\|q_{k,h}^m-q_k(t^m)\|_m^2,\qquad
E_V^2=\frac1M\sum_m\|V_{n,h}^m-R'(t^m)\|_m^2 ,
\]
where $q_k(t)=\bm J_k\cdot\bm n_k$ is the exact outward interface heat flux, which is constant on the circle, and $R'(t)$ is the exact normal velocity. Here $\|\cdot\|_m$ denotes the $L^2(\Gamma_h^m)$ norm.

Table~\ref{tab:ablation} shows the numerical results for the four schemes with $N=6$ and $M=120$. We see that variational flux recovery (Schemes B and D) has little effect on the bulk flux error but gives much smaller interface flux errors. For example, compared with Scheme A, Scheme B reduces the interface flux and normal velocity errors by about $72\%$ and $65\%$, respectively, while the bulk flux error changes by less than $2\%$. Similar results are observed for Schemes C and D.

This is an important observation for the Stefan problem, since the interface velocity is determined by the heat fluxes at the interface. A good approximation of the bulk flux does not necessarily give an accurate interface velocity. The recovered flux includes the residual contributions at the interface nodes and restores the discrete weak heat balance. In this example, it also improves the accuracy of the interface flux and the front position.

\begin{table}[htbp]
	\centering
	\caption{Interface and bulk errors and enthalpy balance in the annulus at $N=6$, $M=120$. The residual tolerance is $10^{-12}$ for A--C and $10^{-13}$ for D.}
	\label{tab:ablation}
	\footnotesize
	\setlength{\tabcolsep}{2pt}
	\renewcommand{\arraystretch}{1.13}
	\begin{tabular*}{\linewidth}{@{\extracolsep{\fill}}lcccccc@{}}
		\toprule
		Scheme & $E_{J,L^2}$ & $E_q$ & $E_V$ & $E_{\Gamma,\infty}$ & $\max_m |R_H^m|$ & $B_{\max}$ \\
		\midrule
		A & $5.16\!\times\!10^{-3}$ & $5.22\!\times\!10^{-3}$ & $4.56\!\times\!10^{-3}$ & $5.57\!\times\!10^{-3}$ & $1.61\!\times\!10^{-2}$ & $8.28\!\times\!10^{-3}$ \\
		B & $5.23\!\times\!10^{-3}$ & $1.46\!\times\!10^{-3}$ & $1.58\!\times\!10^{-3}$ & $4.05\!\times\!10^{-3}$ & $2.22\!\times\!10^{-8}$ & $9.84\!\times\!10^{-9}$ \\
		C & $5.16\!\times\!10^{-3}$ & $5.22\!\times\!10^{-3}$ & $4.56\!\times\!10^{-3}$ & $5.57\!\times\!10^{-3}$ & $1.61\!\times\!10^{-2}$ & $8.28\!\times\!10^{-3}$ \\
		D & $5.23\!\times\!10^{-3}$ & $1.46\!\times\!10^{-3}$ & $1.58\!\times\!10^{-3}$ & $4.05\!\times\!10^{-3}$ & $1.41\!\times\!10^{-12}$ & $1.54\!\times\!10^{-13}$ \\
		\bottomrule
	\end{tabular*}
\end{table}

\begin{figure}[htbp]
	\centering
	\includegraphics[width=0.94\linewidth]{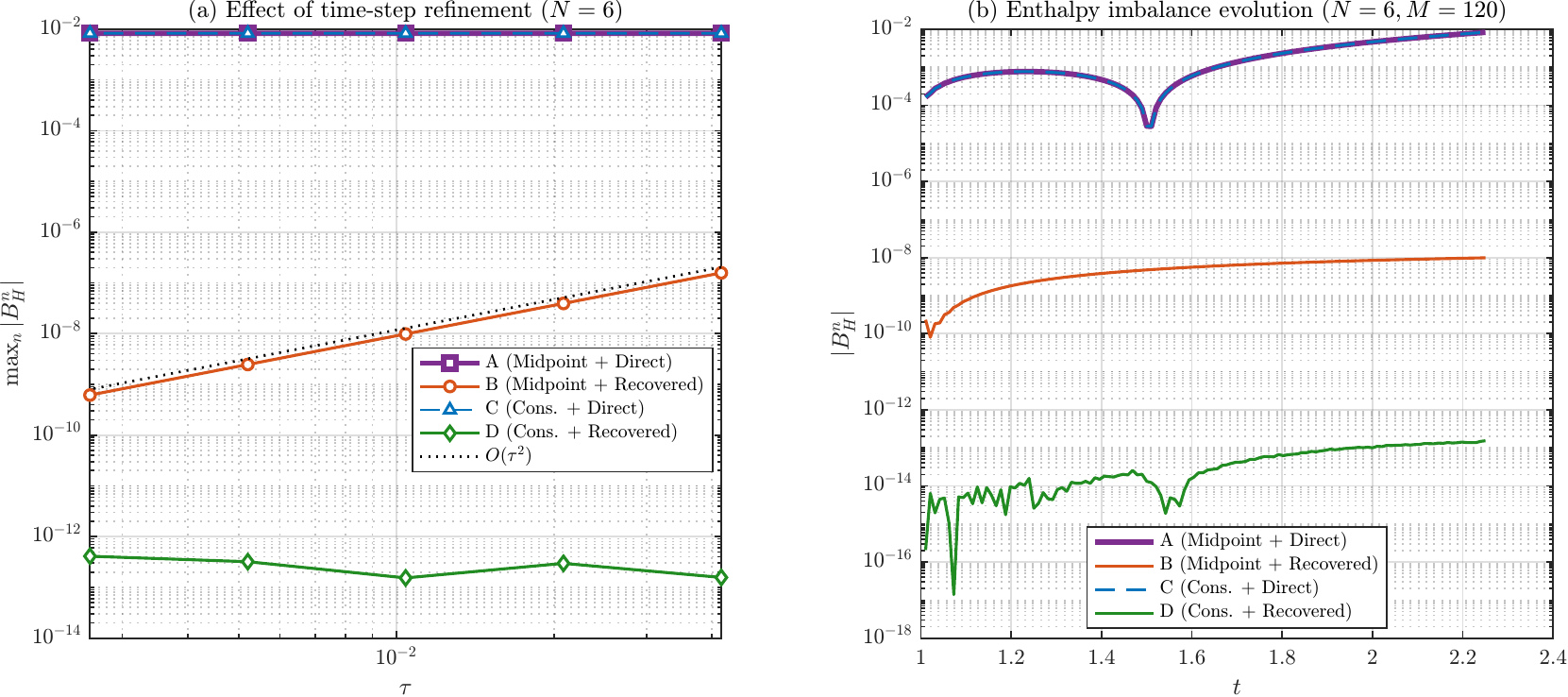}
	\caption{Enthalpy imbalance in the annulus at $N=6$. Panel (a) shows $B_{\max}$ as the time step varies. Panel (b) shows $|B_H^n|$ for $M=120$. A and C nearly coincide in both panels.}
	\label{fig:enthalpy_schemes}
\end{figure}

We next examine the effects of the two corrections on the enthalpy balance. Figure~\ref{fig:enthalpy_schemes} shows the cumulative enthalpy imbalance for the four schemes at fixed $N=6$. We see that the curves for Schemes A and C almost coincide, and the imbalance does not decrease significantly as the time step is reduced. Thus, temporal refinement alone does not remove the interface flux defect at a fixed spatial resolution.

Variational flux recovery (Schemes B and D) eliminates the interface flux defect. In Scheme B, the remaining imbalance is due to the geometric defect. It decreases by about a factor of four when the time step is halved, consistent with the factor $\tau^2$ in the geometric correction term \eqref{eq:geom_corr} of Lemma~\ref{lem:transport}. Although the geometric defect is much smaller than the interface flux defect in this example, its removal is necessary for exact enthalpy balance under general two-dimensional mesh deformation. Scheme D eliminates both defects and reduces the imbalance to the level of solver and roundoff errors.

A further comparison of Schemes C and D for the annular problem with a large contrast in thermal diffusivities is given in Appendix~\ref{app:contrast}. Flux recovery again gives smaller interface flux and velocity errors in these tests. However, a smaller velocity error does not always lead to a smaller front position error.

\subsection{Discrete entropy balance}\label{subsec:entropy}
Unlike the enthalpy balance, the discrete entropy identity contains two defects, which arise from the spatial projection of the inverse temperature and the time discretization, respectively. We now examine how these defects decrease under refinement for Scheme D.

\begin{figure}[htbp]
	\centering
	\includegraphics[width=1\linewidth]{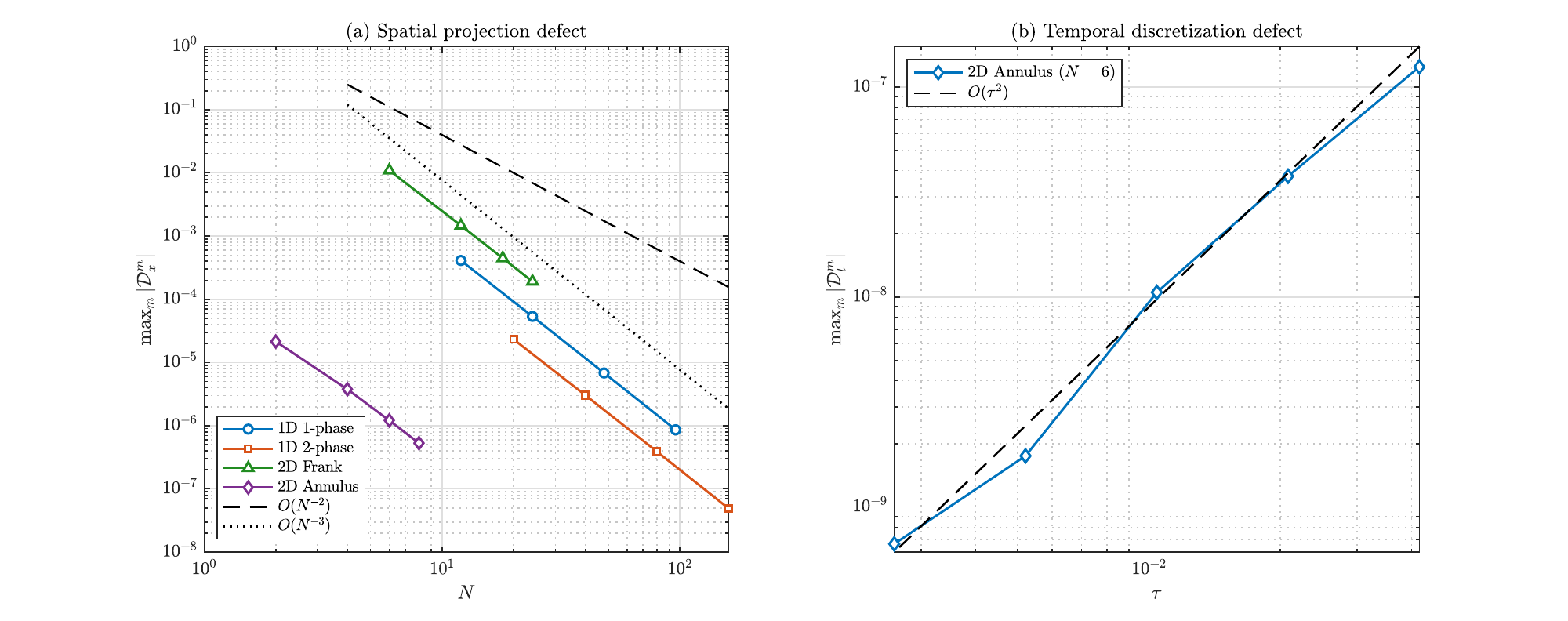}
%	\caption{Entropy defects for Scheme D. Panel (a) shows $\max_m|\mathcal D_x^m|$ for the one- and two-phase intervals, the Frank solution and the annulus (curves 1--4, respectively; see Section~\ref{subsec:accuracy} and Appendix~\ref{app:conv}). Panel (b) shows $\max_m|\mathcal D_t^m|$ in the annulus at $N=6$ for $M=30,60,120,240,480$. The dashed lines indicate reference slopes.}
	\caption{Entropy defects for Scheme D. Panel (a) shows $\max_m|\mathcal D_x^m|$ for the one- and two-phase intervals, the Frank solution and the annulus (see Section~\ref{subsec:accuracy} and Appendix~\ref{app:conv}). Panel (b) shows $\max_m|\mathcal D_t^m|$ in the annulus at $N=6$ for $M=30,60,120,240,480$. The dashed and dotted lines indicate reference slopes.}
	\label{fig:entropy_defects}
\end{figure}

Figure~\ref{fig:entropy_defects}(a) shows the spatial entropy defects for the four benchmarks in Section~\ref{subsec:accuracy} and Appendix~\ref{app:conv}. We see that the defects decrease rapidly with mesh refinement, with an overall decay close to $N^{-3}$. This is faster than the conditional second-order bound in Proposition~\ref{prop:bound}.

To examine the temporal entropy defect, we fix the mesh of the annular problem at $N=6$ and reduce the time step. As shown in Figure~\ref{fig:entropy_defects}(b), the temporal defect decreases at approximately second order, in agreement with the theoretical estimate.

\subsection{Moving contact points and a non-circular interface}
In the previous tests, we mainly considered problems with exact solutions and simple interface geometries. We now examine the performance of the proposed scheme for open and non-circular interfaces, and study the effects of different types of mesh motion on the discrete enthalpy balance.
\subsubsection{Open interface with moving contact points}\label{subsec:ex5}
In $(0,3)\times(0,1)$ let $T_m=2$, $\alpha_1=2$ and $\alpha_2=0.5$.
For $0\le t\le1$ the line $x=s(y,t)=0.5y+1.25t+0.5$ meets the
horizontal walls at two moving contact points. With $z=s(y,t)-x$ the
temperatures and sources are
\[
u_1=e^z-1,\qquad f_1=-1.25e^z\quad (z>0),\qquad
u_2=e^{2z}-1,\qquad f_2=0\quad (z<0).
\]
Each phase is fitted with a triangulated $N\times N$ grid and we take
$M=8N$. All nodes move horizontally. The contact nodes carry the
melting temperature and their residuals are included in the interface
fluxes as in Section~\ref{sec:spaces}.

\begin{figure}[htbp]
	\centering
	\includegraphics[width=1\linewidth]{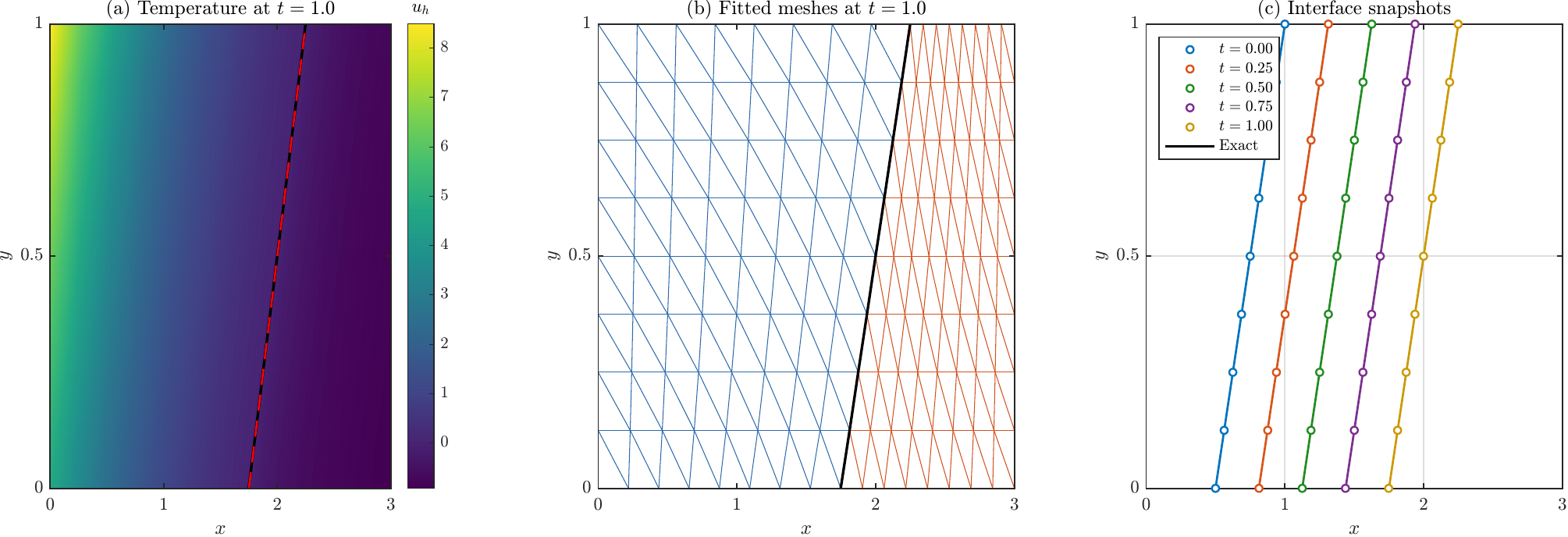}
	\caption{Open front at $N=8$ and $M=64$. Panels (a) and (b) show the final temperature and mesh. Panel (c) compares the computed vertices and exact lines at $t=0,0.25,0.5,0.75,1$.}
	\label{fig:contact_point}
\end{figure}

Figure~\ref{fig:contact_point} shows the temperature and the fitted mesh at the final time, together with the evolution of the interface. The numerical fronts agree well with the exact ones. Both the front and contact-point errors decrease with mesh refinement (see Table~\ref{tab:ex5_conv}).

We note that, since the mesh nodes move only in the horizontal direction, $\det(\nabla\bm w_{h,k}^m)=0$ on every element. By Lemma~\ref{lem:transport}, the mass matrix correction vanishes in this case, and Schemes B and D have the same discrete equations.

\subsubsection{Evolution of a non-circular interface}\label{subsec:ex6}
We next consider a non-circular interface to examine the scheme under more general two-dimensional mesh deformation. We return to the annulus $0.2<r<1$, with $\alpha_1=1$, $\alpha_2=0.5$, $g_1=0.2$ on the inner boundary and $g_2=-0.05$ on the outer boundary. The initial front is an eccentric five-lobed curve,
\[
\bm X_0(\theta)=(0.08,-0.04)+
0.45[1+0.22\cos(5\theta)+0.03\sin(3\theta)](\cos\theta,\sin\theta).
\]
The initial relative temperature is discrete harmonic in each phase and vanishes on the front. We use $4N$ angular subdivisions and $N$ layers in each phase. The initial mesh is obtained by linear interpolation between corresponding boundary and interface vertices. We set $M=10N$ and the time interval is $0\le t\le0.2$. We consider $ N = 6, 8$, and 10.

\begin{figure}[htbp]
	\centering
	\includegraphics[width=1\linewidth]{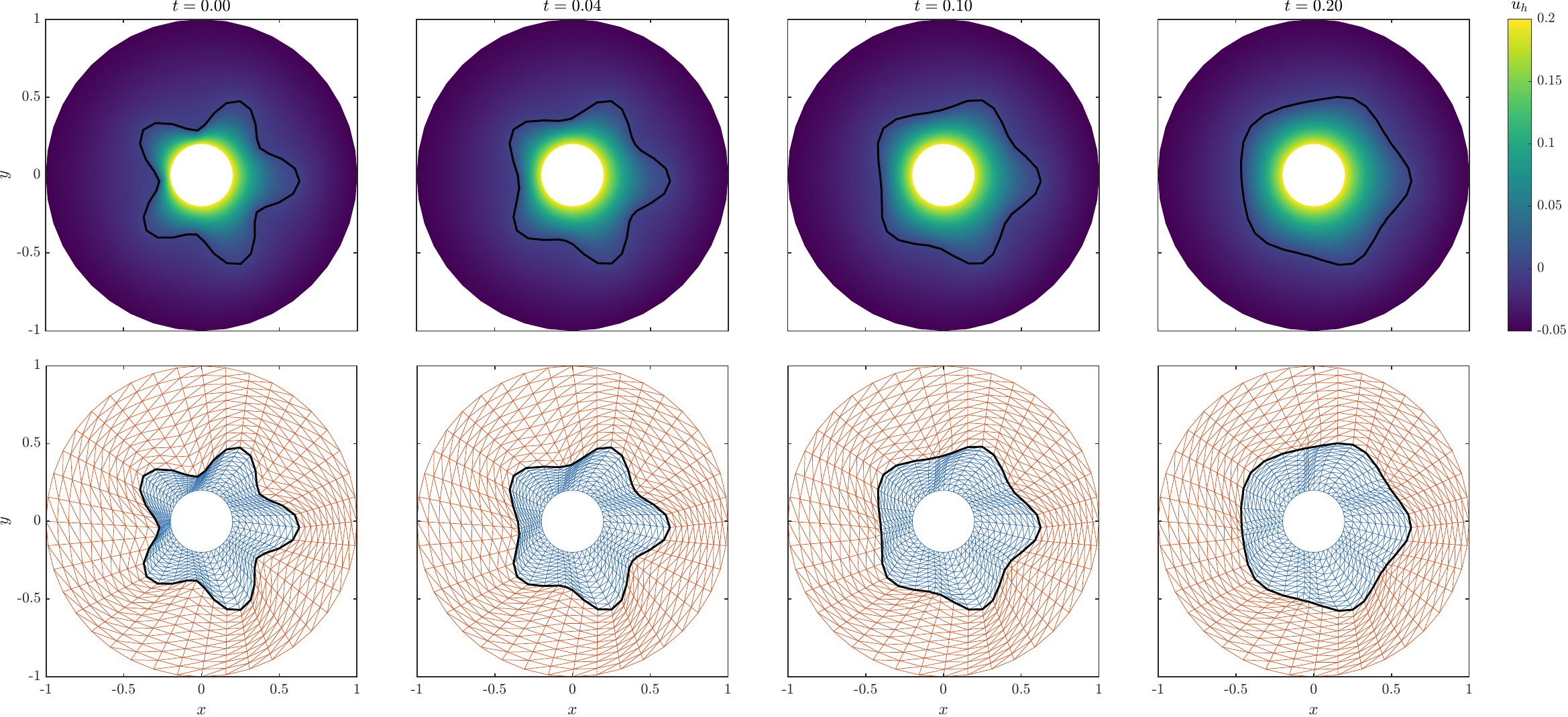}
	\caption{Five-lobed front with $N=10$ and $M=100$. The upper and lower rows show the temperature and fitted mesh at $t=0,0.04,0.10,0.20$.}
	\label{fig:fivelobe_evolution}
\end{figure}

Figure~\ref{fig:fivelobe_evolution} shows the temperature distribution and the fitted meshes at different times for $N=10$. We see that the inner phase expands and the indentations of the initial front gradually become less pronounced. Unlike mean curvature flow, the normal velocity of the interface in this problem is determined by the heat fluxes from the two phases rather than the local curvature.

\begin{figure}[htbp]
	\centering
	\makebox[\linewidth][c]{%
		\includegraphics[width=1.2\linewidth]{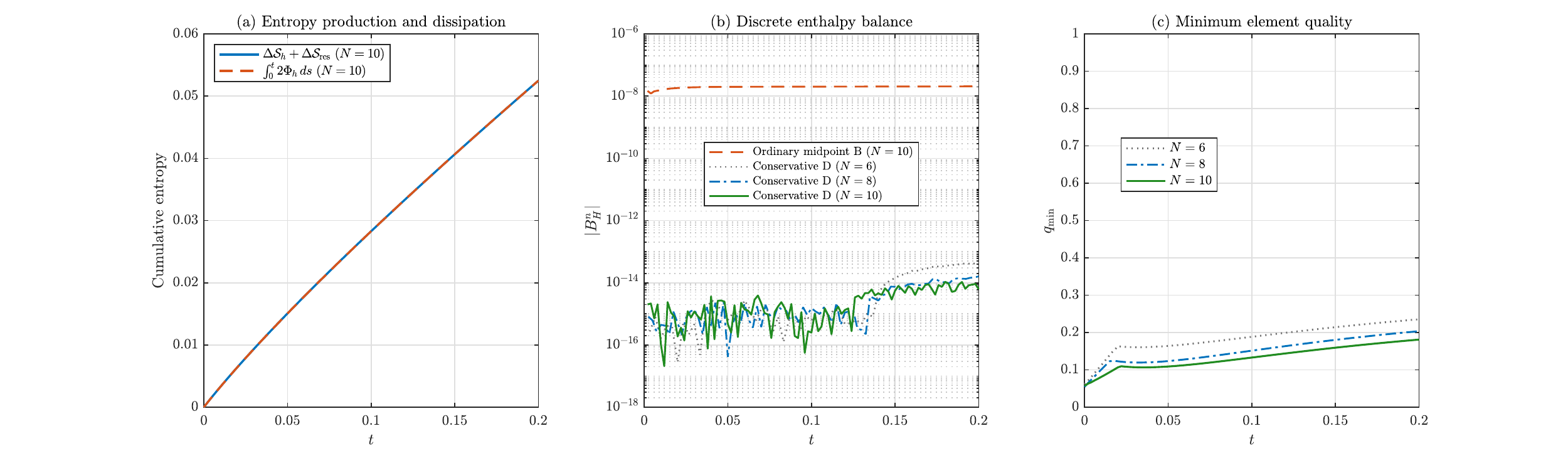}%
	}
	\caption{Five-lobed front. Panel (a) compares the cumulative entropy change and dissipation for D at $N=10$. Panel (b) shows the cumulative enthalpy imbalance for B and D. Panel (c) gives $\min_K q_K$ at each time level for D.}
	\label{fig:fivelobe_thermo}
\end{figure}

In contrast to the unidirectional mesh motion in Section~\ref{subsec:ex5}, the evolution of the five-lobed front involves general two-dimensional mesh deformation. Figure~\ref{fig:fivelobe_thermo}(b) compares the cumulative enthalpy imbalance of Schemes B and D. By Corollary~\ref{cor:imbalance}, the remaining imbalance in Scheme B is due to the geometric defect. With the same residual tolerance of $10^{-12}$, the mass matrix correction reduces the cumulative enthalpy imbalance by more than six orders of magnitude.

Figure~\ref{fig:fivelobe_thermo}(a) shows the cumulative entropy change of the material and reservoirs and the accumulated dissipation for Scheme D. The two curves remain close throughout the computation.

Finally, we examine the mesh quality during the interface evolution. For a triangle $K$ with edge lengths $\ell_i$, we define
$q_K=4\sqrt3\,|K|/\sum_{i}\ell_i^2. $
Figure~\ref{fig:fivelobe_thermo}(c) shows the minimum mesh quality at different times on the three tested meshes. Although some triangles have a relatively small quality measure, all the computations are completed without mesh inversion or remeshing.

%\begin{figure}[htbp]
%	\centering
%	\includegraphics[width=.94\linewidth]{fig9_fivelobe_thermo.pdf}
%	\caption{Five-lobed front. Panel (a) compares the cumulative entropy change and dissipation for D at $N=10$. Panel (b) shows the cumulative enthalpy imbalance for B and D. Panel (c) gives $\min_K q_K$ at each time level for D.}
%	\label{fig:fivelobe_thermo}
%\end{figure}

\FloatBarrier

\FloatBarrier

\section{Conclusions}\label{sec:conclusions}

In this paper, we develop an enthalpy-conservative mixed finite element method for the Stefan problem on moving meshes. We first derive a mixed formulation of the Stefan problem using the Onsager variational principle. In the spatial discretization, we use variational flux recovery to ensure the consistency between the discrete heat balance and the Stefan condition. This leads to an exact semi-discrete enthalpy balance. To preserve this property at the fully discrete level, we introduce a conservative midpoint scheme by taking the mean of the mass matrices at the two time levels. We further derive a defect identity, which helps explain why both flux recovery and mass matrix correction are needed for enthalpy conservation in general.

The mixed formulation also provides a natural way to study the discrete entropy balance. We establish a fully discrete entropy identity and show that the defects arising from spatial projection and time discretization are of order \(O(h^2)\) and \(O(\tau^2)\), respectively, under suitable assumptions.

Numerical examples verify the theoretical results and demonstrate the accuracy of the proposed method. In particular, variational flux recovery improves the accuracy of the interface flux and velocity even when the bulk flux errors remain comparable. The numerical results also illustrate the importance of the mass matrix correction for enthalpy conservation under general mesh deformation. 
%The method works well for both single-phase and two-phase problems, including problems with open interfaces and moving contact points and those with non-circular closed interfaces.
The method works well for both single-phase and two-phase problems. It can also handle open interfaces with moving contact points and non-circular closed interfaces.

It remains an open question to establish the convergence of the coupled moving-mesh method. It is also interesting to study how to preserve the enthalpy balance when remeshing is needed. We leave these questions for future work.

\appendix
\section{Proof of the entropy defect estimates}
\label{app:bound}

\begin{proof}
	We estimate the spatial and temporal defects separately.
	
	\paragraph{Spatial defect}
	For each phase, write $T=T_{h,k}^m$ and
	$\lambda=\lambda_{h,k}^m$.
	Let $I_h$ denote the nodal interpolation operator.
	On each element $K$, with barycentric coordinates $\ell_i$
	and nodal temperatures $T_i$, we have
	\[
	I_h(T^{-1})-T^{-1}
	=\sum_i\ell_i\frac{(T_i-T)^2}{T^2T_i}.
	\]
	Since $T\ge T_*>0$ and $T$ is piecewise linear,
	\[
	0\le I_h(T^{-1})-T^{-1}
	\le \frac{h^2}{T_*^3}
	\|\nabla T\|_{L^\infty(K)}^2.
	\]
	By construction, $\lambda$ and $I_h(T^{-1})$
	have the same boundary nodal values.
	The projection equation \eqref{eq:full_proj} therefore gives
	\[
	\|T^{-1}-\lambda\|_{L^2(\Omega_{h,k}^m)}
	\le
	\|T^{-1}-I_h(T^{-1})\|_{L^2(\Omega_{h,k}^m)}
	\le Ch^2.
	\]
	Applying the Cauchy--Schwarz inequality to the spatial defect
	in \eqref{eq:full_defect}, together with
	\eqref{eq:entropy_hyp}, yields
	\[
	|\mathcal D_x^m|\le Ch^2.
	\]
	
	\paragraph{Temporal defect}
	Along the linear nodal paths introduced in
	Section~\ref{sec:time}, define
	\[
	g(s)=\sum_k\sum_{K\in\mathcal T_{h,k}^m}
	\int_K J_K(s)
	\log\frac{T_{h,k}^m+s\dot u_{A,h,k}^m}{T_m}
	\,d\bm x,
	\qquad |s|\le\frac{\tau}{2}.
	\]
	By construction,
	\[
	\delta_\tau\mathcal S_{b,h}
	=\frac{g(\tau/2)-g(-\tau/2)}{\tau}.
	\]
	Since $\log(T_{h,k}^m/T_m)=0$ on $\Gamma_h^m$
	and $\bm w_{h,k}^m\cdot\bm n_{k,h}^m=0$
	on $\Gamma_{D,h,k}^m$, the transport theorem gives
	\[
	g'(0)=
	\sum_k\bigl(\theta_{h,k}^m,
	(T_{h,k}^m)^{-1}\bigr)_k^m.
	\]
	
	For brevity, write $a=\dot u_{A,h,k}^m$
	and $z=T_{h,k}^m+sa$ on each element.
	Using \eqref{eq:jacobian_poly}, we obtain
	\[
	\frac{d^3}{ds^3}
	\left[J_K(s)\log\frac{z}{T_m}\right]
	=
	\frac{2J_K(s)a^3}{z^3}
	-\frac{3J_K'(s)a^2}{z^2}
	+\frac{6D_Ka}{z}.
	\]
	Under the positivity and regularity assumptions in
	Proposition~\ref{prop:bound}, the expression above
	is uniformly bounded. Consequently, the centered
	difference estimate yields
	\[
	\left|
	\delta_\tau\mathcal S_{b,h}
	-\sum_k\bigl(\theta_{h,k}^m,
	(T_{h,k}^m)^{-1}\bigr)_k^m
	\right|
	\le
	\frac{\tau^2}{24}
	\sup_{|s|\le\tau/2}|g'''(s)|
	\le C\tau^2.
	\]
	
	Moreover, the projection estimate above implies that
	$\|\lambda_{h,k}^m\|_{L^2(\Omega_{h,k}^m)}$
	is uniformly bounded. Hence, by \eqref{eq:geom_corr}
	and \eqref{eq:entropy_hyp},
	\[
	|C_k^m(\lambda_{h,k}^m)|
	\le
	\frac{\tau^2}{4}
	\max_{K\in\mathcal T_{h,k}^m}|D_K|
	\|\dot u_{A,h,k}^m\|_{L^2(\Omega_{h,k}^m)}
	\|\lambda_{h,k}^m\|_{L^2(\Omega_{h,k}^m)}
	\le C\tau^2.
	\]
	Combining these estimates with the definition of
	$\mathcal D_t^m$ in \eqref{eq:full_defect} gives
	\[
	|\mathcal D_t^m|\le C\tau^2.
	\]
	This completes the proof.
\end{proof}

\section{Additional numerical results}\label{app:conv}
\setcounter{figure}{0}
\setcounter{table}{0}
\setlength{\floatsep}{5pt plus 2pt minus 2pt}
\setlength{\textfloatsep}{7pt plus 2pt minus 2pt}
\setlength{\intextsep}{5pt plus 2pt minus 2pt}
\setlength{\abovecaptionskip}{4pt}
\setlength{\belowcaptionskip}{2pt}
\setlength{\abovedisplayskip}{5pt plus 2pt minus 2pt}
\setlength{\belowdisplayskip}{5pt plus 2pt minus 2pt}
\setlength{\abovedisplayshortskip}{3pt plus 2pt minus 1pt}
\setlength{\belowdisplayshortskip}{3pt plus 2pt minus 1pt}
\setlength{\parskip}{0pt}
\renewcommand{\topfraction}{0.95}
\renewcommand{\bottomfraction}{0.85}
\renewcommand{\textfraction}{0.05}
\renewcommand{\floatpagefraction}{0.80}
\setcounter{topnumber}{3}
\setcounter{bottomnumber}{2}
\setcounter{totalnumber}{4}
\renewcommand{\thefigure}{B.\arabic{figure}}
\renewcommand{\thetable}{B.\arabic{table}}

\subsection{Single-phase benchmarks}
We consider two single-phase Stefan problems to further examine
the accuracy and conservation property of Scheme D.

\paragraph{A retreating front in one dimension}
On $-2<x<s(t)$ with $\alpha_1=1$, the exact solution is
\cite{Baines2005}
\[
u_1(x,t)=e^{x+t}-1,\qquad s(t)=-t .
\]
For $0\le t\le1$, the interval shrinks from length 2 to length 1.
We divide the initial interval into $N$ equal elements and take $M=2N$.

\paragraph{The Frank solution}
In $(-4,4)^2$, the active phase lies outside the circle
$r=R(t)=S\sqrt t$, where $r=|\bm x|$, $S\simeq1.5621239$, and
$\alpha_1=1$. The Frank solution \cite{Frank1950,Baines2005} is
\[
u_1(r,t)=-\frac12\left[1-\frac{E_1(r^2/(4t))}{E_1(S^2/4)}\right],
\]
where $E_1$ is defined in Section~\ref{subsec:accuracy}.
The unit normal points towards the center, so $V_n=-R'(t)$.
Along each of $4N$ equally spaced rays, the initial radii are
\[
\begin{gathered}
	r_j=S+(4-S)\xi_j+(\rho(\theta)-4)\xi_j^2,\\
	\xi_j=j/N,\qquad
	\rho(\theta)=\frac4{\max(|\cos\theta|,|\sin\theta|)},
	\qquad j=0,\ldots,N.
\end{gathered}
\]
We take $M=4N$ over $1\le t\le1.5$. When computing the errors,
the exact temperature and its gradient are set to zero inside
the circle, while the exact flux is extended across the interface
using its radial expression.

%Table~\ref{tab:singlephase_conv} shows convergence behaviour similar
%to that in Section~\ref{subsec:accuracy}: approximately second-order
%convergence in the temperature and flux $L^2$ errors and the interface
%position error, and first-order convergence in the temperature $H^1$
%seminorm. The enthalpy imbalance remains very small on all tested grids,
%showing that the proposed scheme also works well for single-phase problems.

Table~\ref{tab:singlephase_conv} shows similar convergence
rates to those in Section~\ref{subsec:accuracy}, with
negligible enthalpy imbalance on all tested grids.

\begin{table}[!htbp]
	\centering
	\caption{Additional single-phase accuracy tests for Scheme D under joint space--time refinement. Parentheses give observed orders.}
	\label{tab:singlephase_conv}
	\footnotesize
	\setlength{\tabcolsep}{2pt}
	\renewcommand{\arraystretch}{1.02}
	\begin{tabular*}{\linewidth}{@{\extracolsep{\fill}}rccccc@{}}
		\toprule
		$N$ & $E_{u,L^2}$ & $E_{u,H^1}$ & $E_{J,L^2}$ & $E_{\Gamma,\infty}$ & $B_{\max}$ \\
		\midrule
		\multicolumn{6}{@{}l}{\emph{One-dimensional single-phase front, $M=2N$}} \\
		12 & $1.64\!\times\!10^{-3}$ \phantom{(0.00)} & $1.75\!\times\!10^{-2}$ \phantom{(0.00)} & $3.56\!\times\!10^{-3}$ \phantom{(0.00)} & $3.38\!\times\!10^{-3}$ \phantom{(0.00)} & $4.65\!\times\!10^{-14}$ \\
		24 & $4.43\!\times\!10^{-4}$ \textnormal{(1.89)} & $8.80\!\times\!10^{-3}$ \textnormal{(0.99)} & $9.53\!\times\!10^{-4}$ \textnormal{(1.90)} & $8.95\!\times\!10^{-4}$ \textnormal{(1.92)} & $1.00\!\times\!10^{-13}$ \\
		48 & $1.15\!\times\!10^{-4}$ \textnormal{(1.95)} & $4.43\!\times\!10^{-3}$ \textnormal{(0.99)} & $2.46\!\times\!10^{-4}$ \textnormal{(1.95)} & $2.30\!\times\!10^{-4}$ \textnormal{(1.96)} & $5.23\!\times\!10^{-13}$ \\
		96 & $2.93\!\times\!10^{-5}$ \textnormal{(1.97)} & $2.23\!\times\!10^{-3}$ \textnormal{(0.99)} & $6.26\!\times\!10^{-5}$ \textnormal{(1.98)} & $5.83\!\times\!10^{-5}$ \textnormal{(1.98)} & $4.16\!\times\!10^{-14}$ \\
		\midrule
		\multicolumn{6}{@{}l}{\emph{Two-dimensional Frank solution, $M=4N$}} \\
		6 & $1.97\!\times\!10^{-2}$ \phantom{(0.00)} & $2.56\!\times\!10^{-1}$ \phantom{(0.00)} & $4.96\!\times\!10^{-2}$ \phantom{(0.00)} & $2.49\!\times\!10^{-2}$ \phantom{(0.00)} & $3.75\!\times\!10^{-13}$ \\
		12 & $5.79\!\times\!10^{-3}$ \textnormal{(1.77)} & $1.27\!\times\!10^{-1}$ \textnormal{(1.01)} & $1.34\!\times\!10^{-2}$ \textnormal{(1.89)} & $6.71\!\times\!10^{-3}$ \textnormal{(1.89)} & $6.91\!\times\!10^{-13}$ \\
		18 & $2.70\!\times\!10^{-3}$ \textnormal{(1.88)} & $8.45\!\times\!10^{-2}$ \textnormal{(1.01)} & $6.12\!\times\!10^{-3}$ \textnormal{(1.94)} & $3.09\!\times\!10^{-3}$ \textnormal{(1.92)} & $1.23\!\times\!10^{-12}$ \\
		24 & $1.55\!\times\!10^{-3}$ \textnormal{(1.92)} & $6.33\!\times\!10^{-2}$ \textnormal{(1.00)} & $3.50\!\times\!10^{-3}$ \textnormal{(1.94)} & $1.78\!\times\!10^{-3}$ \textnormal{(1.91)} & $2.61\!\times\!10^{-12}$ \\
		\bottomrule
	\end{tabular*}
\end{table}

%Figure~\ref{fig:1d_profiles} compares the numerical and exact
%temperature profiles for the one-dimensional single-phase and two-phase
%problems. Figure~\ref{fig:frank_2d} shows the temperature and mesh at
%different times for the Frank problem. The numerical solutions agree
%well with the exact solutions.

\begin{figure}[!htbp]
	\centering
	\includegraphics[width=.74\linewidth]{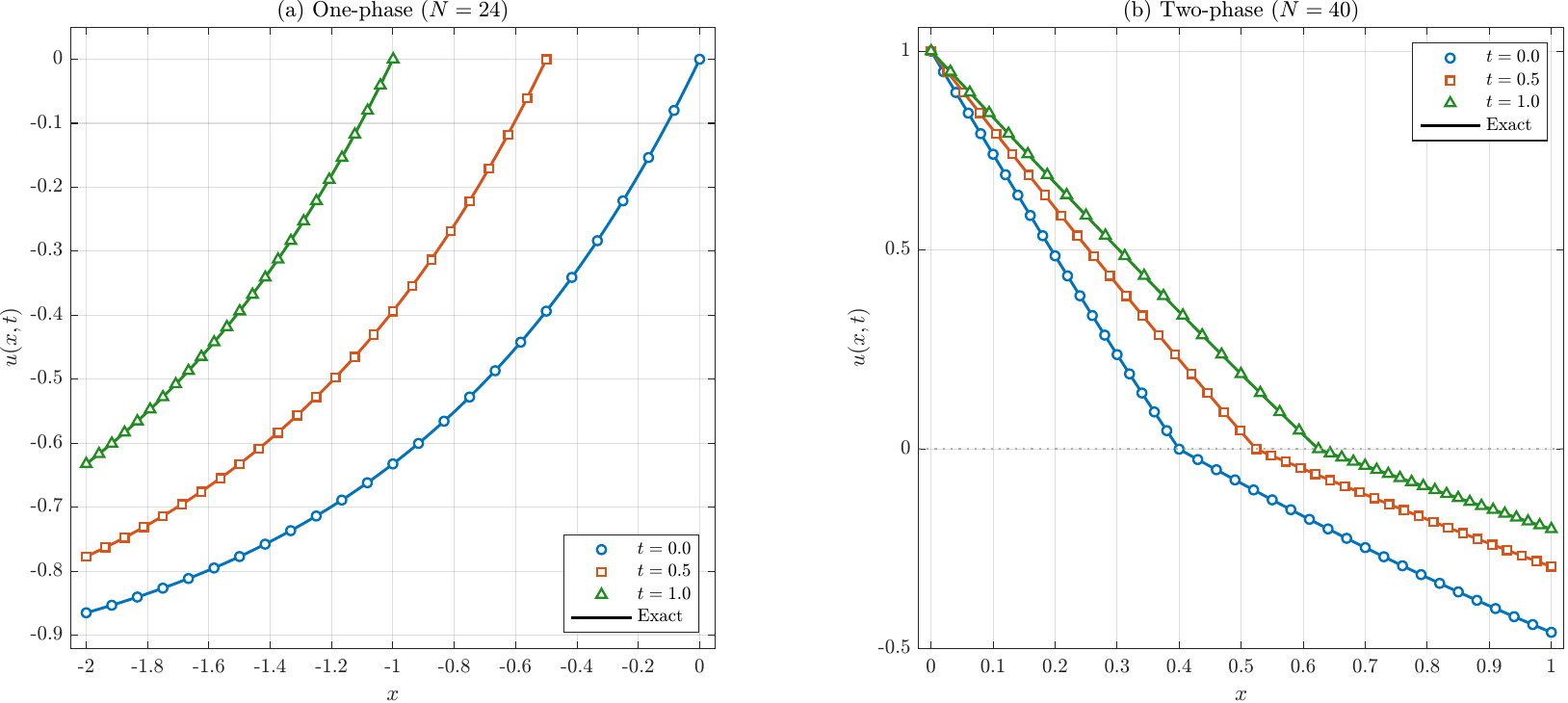}
	\caption{Temperature profiles at $t=0,0.5,1$. The curves are exact solutions and the symbols are nodal values for (a) the single-phase test with $N=24$ and (b) the two-phase similarity solution with $N=40$.}
	\label{fig:1d_profiles}
\end{figure}

\begin{figure}[!htbp]
	\centering
	\includegraphics[width=.86\linewidth]{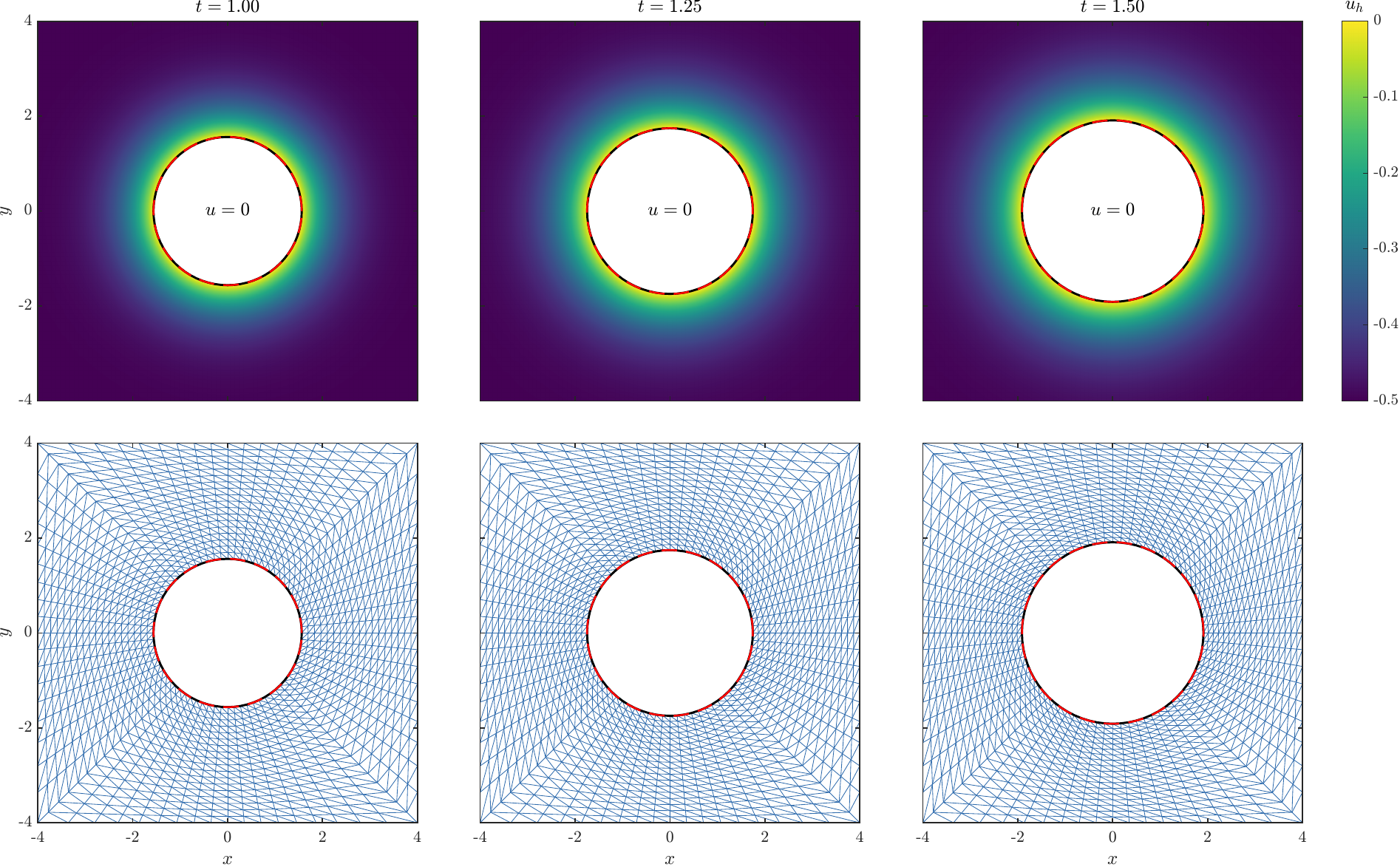}
	\caption{Frank solution with $N=18$ and $M=72$. The upper row shows the temperature at $t=1,1.25,1.5$ and the lower row shows the mesh. The numerical front is black and the exact circle is dashed red.}
	\label{fig:frank_2d}
\end{figure}

Figures~\ref{fig:1d_profiles} and \ref{fig:frank_2d}
illustrate the one-dimensional and Frank solutions,
showing good agreement between the numerical and
exact solutions.

%\subsection{Flux recovery with a large contrast in thermal diffusivities}
%\label{app:contrast}
%We repeat the C--D comparison for the annular problem in
%Section~\ref{subsec:accuracy} with $\alpha_1=1$, $\alpha_2=0.01$,
%and $T_m=2$ to keep the absolute temperature positive.
%The exact interface follows the same evolution law as before,
%and the same mesh construction is used.
%
%Table~\ref{tab:contrast_recovery} shows that variational flux recovery
%reduces the interface flux and velocity errors on all tested grids,
%although the bulk flux error is slightly larger on some grids.
%This is consistent with the results in Section~\ref{subsec:ablation}.
%A smaller velocity error does not always lead to a smaller interface
%position error, as seen for $N=8$. Nevertheless, Scheme D preserves
%the discrete enthalpy balance on all tested grids.

\subsection{Flux recovery with a large contrast in thermal diffusivities}
\label{app:contrast}
We repeat the C--D comparison for the annular problem in
Section~\ref{subsec:accuracy} with $\alpha_1=1$, $\alpha_2=0.01$,
and $T_m=2$ to keep the absolute temperature positive.
The interface evolution law and mesh construction are unchanged.

Table~\ref{tab:contrast_recovery} shows that flux recovery
reduces the interface flux and velocity errors on all tested grids,
but does not always reduce the bulk flux and interface position
errors. Scheme D preserves the discrete enthalpy balance.

\begin{table}[!htbp]
	\centering\footnotesize
	\caption{High-contrast annulus. Each error ratio is D divided by C at
		the same $N$ and $M=20N$. Both methods use the endpoint mean.
		The final two columns give absolute imbalances.}\label{tab:contrast_recovery}
	\begin{tabular*}{\linewidth}{@{\extracolsep{\fill}}rcccccc@{}}
		\toprule
		$N$ & $E_{J,L^2}$ & $E_q$ & $E_V$ & $E_{\Gamma,\infty}$ & $B_{\max}$ (C) & $B_{\max}$ (D)\\
		\midrule
		2 & 0.995 & 0.482 & 0.539 & 0.858 & $\sci{1.02}{-1}$ & $\sci{1.05}{-13}$ \\
		4 & 1.106 & 0.522 & 0.518 & 0.781 & $\sci{3.69}{-2}$ & $\sci{3.63}{-13}$ \\
		6 & 1.160 & 0.597 & 0.578 & 0.940 & $\sci{1.17}{-2}$ & $\sci{1.87}{-13}$ \\
		8 & 1.178 & 0.672 & 0.666 & 1.073 & $\sci{7.20}{-3}$ & $\sci{7.84}{-14}$ \\
		\bottomrule
	\end{tabular*}
\end{table}

%\subsection{Accuracy at moving contact points}
%For the open-interface problem in Section~\ref{subsec:ex5},
%we also compute the maximum horizontal position error at the two
%contact points, denoted by $E_{\rm contact}$.
%
%Table~\ref{tab:ex5_conv} shows similar convergence behavior for the
%temperature and flux errors to that in the previous tests. Both the
%interface position error and the contact-point error decrease under
%refinement, indicating that the proposed scheme can accurately
%describe the motion of the contact points.
\subsection{Accuracy at moving contact points}
For the open-interface problem in Section~\ref{subsec:ex5},
let $E_{\rm contact}$ denote the maximum horizontal position
error at the two contact points.
Table~\ref{tab:ex5_conv} shows that both the interface and
contact-point errors decrease under refinement.

\begin{table}[!htbp]
	\centering
	\caption{Open front with $M=8N$. The last column restricts the maximum horizontal position error to the two contact points.}
	\label{tab:ex5_conv}
	\footnotesize
	\setlength{\tabcolsep}{2pt}
	\renewcommand{\arraystretch}{1.02}
	\begin{tabular*}{\linewidth}{@{\extracolsep{\fill}}rccccc@{}}
		\toprule
		$N$ & $E_{u,L^2}$ & $E_{u,H^1}$ & $E_{J,L^2}$ & $E_{\Gamma,\infty}$ & $E_{\rm contact}$ \\
		\midrule
		4 & $1.10\!\times\!10^{-1}$ \phantom{(0.00)} & $1.18\!\times\!10^{0}$ \phantom{(0.00)} & $7.00\!\times\!10^{-1}$ \phantom{(0.00)} & $1.81\!\times\!10^{-2}$ \phantom{(0.00)} & $1.81\!\times\!10^{-2}$ \phantom{(0.00)} \\
		6 & $4.50\!\times\!10^{-2}$ \textnormal{(2.20)} & $8.03\!\times\!10^{-1}$ \textnormal{(0.96)} & $3.18\!\times\!10^{-1}$ \textnormal{(1.95)} & $4.86\!\times\!10^{-3}$ \textnormal{(3.25)} & $4.86\!\times\!10^{-3}$ \textnormal{(3.25)} \\
		8 & $2.40\!\times\!10^{-2}$ \textnormal{(2.18)} & $6.02\!\times\!10^{-1}$ \textnormal{(1.00)} & $1.83\!\times\!10^{-1}$ \textnormal{(1.92)} & $2.11\!\times\!10^{-3}$ \textnormal{(2.89)} & $1.95\!\times\!10^{-3}$ \textnormal{(3.17)} \\
		10 & $1.48\!\times\!10^{-2}$ \textnormal{(2.16)} & $4.79\!\times\!10^{-1}$ \textnormal{(1.02)} & $1.19\!\times\!10^{-1}$ \textnormal{(1.91)} & $1.43\!\times\!10^{-3}$ \textnormal{(1.74)} & $9.90\!\times\!10^{-4}$ \textnormal{(3.04)} \\
		\bottomrule
	\end{tabular*}
\end{table}

\section*{Declarations}
During the preparation of this work, the authors used AI tools to search literature and to improve the English writing and readability of the paper.

\FloatBarrier
\bibliographystyle{siamplain}
%\bibliography{Stefan_references_CN_6_final}
\bibliography{Stefan_references_SISC}
\end{document}